\documentclass[11pt,a4paper]{article}

\usepackage[T1]{fontenc}
\usepackage{times}
\usepackage{amsmath}
\usepackage{amsthm,amssymb,bm}
\usepackage{microtype}
\usepackage[english]{babel}
\usepackage[margin=1.0in]{geometry}
\usepackage[colorlinks=true,linkcolor=blue,citecolor=blue,urlcolor=blue]{hyperref}

\numberwithin{equation}{section}

\newtheoremstyle{statement}{\topsep}{\topsep}{\itshape}{}{\bfseries}{.}{0.5em}{}
\newtheoremstyle{description}{\topsep}{\topsep}{\normalfont}{}{\bfseries}{.}{0.5em}{}
\theoremstyle{statement}
\newtheorem{theorem}{Theorem}[section]
\newtheorem{lemma}[theorem]{Lemma}
\newtheorem{proposition}[theorem]{Proposition}
\theoremstyle{description}
\newtheorem{remark}[theorem]{Remark}
\newtheorem*{model}{The model}

\makeatletter
\def\institute#1{\gdef\@institute{#1}}
\gdef\@institute{}
\def\email#1{{Email: \ttfamily #1}}

\renewcommand\maketitle{\par
  \begingroup
    \renewcommand\thefootnote{\@fnsymbol\c@footnote}
    \newpage
    \null
    \begin{center}
      {\Large\bfseries \@title\par}\vskip0.6truecm
      \normalsize\@date
    \end{center}
    \vskip 0.8cm
    \setbox\@tempboxa\hbox{\large\bfseries\quad1}
    \@tempdimb\wd\@tempboxa
    \@tempdima\linewidth\advance\@tempdima by -2\@tempdimb
    \noindent\hspace{\@tempdimb}%
    \begin{minipage}{\@tempdima}
      {\large\bfseries\@author}\par
      \vskip 1em
      \normalfont\small\rmfamily
      \@institute
    \end{minipage}
    \par
    \vskip 1.5em
    \thispagestyle{empty}\@thanks
  \endgroup
  \setcounter{footnote}{0}
}

\renewenvironment{abstract}{
  \setbox\@tempboxa\hbox{\bfseries\large\quad1}
  \@tempdimb\wd\@tempboxa
  \@tempdima\linewidth\advance\@tempdima by -2\@tempdimb
  \noindent\hspace{\@tempdimb}%
  \begin{minipage}{\@tempdima}
  \subsection*{\abstractname}\small\parindent1em\ignorespaces
}{
  \end{minipage}\par\vskip1em
}
\def\keywords#1{\@tempdimb\parindent\parindent0em
  \vspace{1em}{\small\textit{Keywords:} #1}
  \parindent \@tempdimb}

\renewcommand\section{\@startsection {section}{1}{\z@}
                                   {-3ex \@plus -1ex \@minus -.2ex}
                                   {2ex \@plus.2ex}
                                   {\normalfont\large\bfseries}}
\renewcommand\subsection{\@startsection{subsection}{2}{\z@}
                                     {-2ex\@plus -1ex \@minus -.2ex}
                                     {0.8ex \@plus .2ex}
                                     {\normalfont\normalsize\bfseries}}

\newcommand{\ps@MHheadings}{
  \renewcommand{\@oddhead}{{\leftmark}\hfil\textbf{\thepage}}
  \renewcommand{\@oddfoot}{}
}
\makeatother

\begin{document}
\allowdisplaybreaks
\date{\today}
\title{Quantitative propagation of chaos for the Landau equation via microcanonical binary collisions}
\author{Kai Du}
\institute{Shanghai Center for Mathematical Sciences, Fudan University, Shanghai, China. \\
\email{kdu@fudan.edu.cn}}

\maketitle
\thispagestyle{empty}

\begin{abstract}
This paper proves quantitative propagation of chaos for a microcanonical binary-collision approximation of the spatially homogeneous Landau equation with very soft potentials, including the Coulomb case.
Under suitable assumptions on the initial data, the per-particle relative entropy of the joint particle law with respect to the tensorized Landau solution is bounded by $C_T(N^{-1}+h)$ uniformly on any finite time interval $[0,T]$,
where $N$ is the number of particles and $h$ is the grazing parameter.
This gives an $L^1$ convergence rate of order $\sqrt{N^{-1}+h}$ for fixed-order marginals.
Letting $h\to0$ at fixed $N$ yields a per-particle relative entropy bound of order $N^{-1}$ for the $N$-particle Landau diffusion.

\keywords{Landau equation, Coulomb potential, binary collision, quantitative propagation of chaos, relative entropy}
\end{abstract}

\section{Introduction}\label{sec:introduction}

The spatially homogeneous Landau equation describes how the velocity distribution of particles in a dilute plasma evolves under the cumulative effect of many small-angle deflections due to grazing collisions.
It is a nonlinear, nonlocal, singular, and degenerate parabolic equation.
Landau originally introduced this equation for Coulomb interactions.
At the kinetic level, it can be obtained formally from the Boltzmann equation in the grazing-collision limit;
see~\cite{Lan,Vil} for its derivation.
The equation describes the time evolution of the velocity distribution $f_t:\mathbb{R}^3\to[0,\infty)$ by
\begin{equation}
\partial_t f_t(v)=\frac{1}{2}\nabla_v\cdot
\int_{\mathbb{R}^3}a(v-w)\big[f_t(w)\nabla_v f_t(v)-f_t(v)\nabla_w f_t(w)\big]\,\mathrm{d}w,
\label{eq:landau}
\end{equation}
where the collision kernel is
\[
a(z)=|z|^{\gamma+2}(I-\hat z\otimes\hat z),\quad
\hat z=z/|z|,\quad \gamma\in[-3,1].
\]
This paper treats the range $-3\le\gamma\le-2$, including the Coulomb potential $\gamma=-3$.

Kac~\cite{Kac} proposed to construct Boltzmann-type particle models for kinetic equations using random binary collisions.
In his spirit, we constructed in~\cite{Du} a microcanonical binary-collision particle system and proved the qualitative propagation of chaos in the joint mean-field and grazing-collision limit for all $\gamma\in[-3,1]$.
This paper aims to estimate the per-particle relative entropy of the joint particle density with respect to the product density of the Landau solution.

\begin{model}
For $N\ge2$, the $N$-particle \emph{microcanonical binary-collision} (MBC) process
\[
\bm{v}^{N}(t)=(v_{1}^{N}(t),\dots,v_{N}^{N}(t)),\quad t\ge0
\]
is a \emph{pure-jump} continuous-time Markov process on $\mathbb{R}^{3N}$ defined as follows.
We call the grazing parameter $h\in(0,1)$ the collision step size.
Jumps occur at Poisson times with rate $\lambda=N/h$.
At each jump, choose an unordered pair $\{i,j\}\subset\{1,\dots,N\}$ uniformly from all $\binom{N}{2}$ pairs.
If $v_i\neq v_j$, write the relative direction $e_{ij}=(v_i-v_j)/|v_i-v_j|\in\mathbb{S}^{2}$, evolve $e_{ij}$ by spherical Brownian motion with generator $\Delta_{\mathbb{S}^{2}}$ for (virtual) time
\[
\tau_{ij}=h|v_i-v_j|^\gamma,
\]
obtaining $e_{ij}'$, and then update
\[
v_{i}'=\frac{v_i+v_j}{2}+\frac{|v_i-v_j|}{2}\,e_{ij}',\qquad
v_{j}'=\frac{v_i+v_j}{2}-\frac{|v_i-v_j|}{2}\,e_{ij}',
\]
leaving all other coordinates unchanged (do nothing if $v_i=v_j$).
Each jump is a rigid rotation in the two-body subspace, so total momentum $\sum_i v_i$ and energy $\frac12\sum_i|v_i|^2$ are conserved along the entire trajectory.
Every sample path thus remains on the corresponding microcanonical shell (Boltzmann sphere), and the dynamics is reversible with respect to the microcanonical measure.
\end{model}

Write $\bm{v}=(v_1,\dots,v_N)\in\mathbb{R}^{3N}$ for the particle configuration, and $\langle v\rangle:=(1+|v|^2)^{1/2}$.
Let $F^{N,h}_t:\mathbb{R}^{3N}\to[0,\infty)$ be the joint probability density of the particle system at time $t$.
For two probability densities $F,G$, define the \emph{per-particle relative entropy} by
\[
H_N(F\,|\,G)=\frac{1}{N}\int_{\mathbb{R}^{3N}}F\log\frac{F}{G}\,\mathrm{d}\bm{v}.
\]
Our main result is the following.

\begin{theorem}\label{thm:entropy-rate}
Fix $\gamma\in[-3,-2]$.
Let $f_0$ be a strictly positive $C^2$ probability density on $\mathbb{R}^3$ with zero mean and unit variance.
Assume that there exist positive constants $c_0,C_0$ such that, for all $v\in\mathbb{R}^3$,
\begin{equation}
f_0(v)\le C_0e^{-c_0|v|^2},\quad
|\nabla\log f_0(v)|\le C_0\langle v\rangle,\quad
|\nabla^2\log f_0(v)|\le C_0\langle v\rangle^2.
\label{eq:initial-data}
\end{equation}
Suppose that $F_0^{N,h}=f_0^{\otimes N}$, and let $f_t$ be the solution to the Landau equation \eqref{eq:landau} with initial data $f_0$.
Then for every $T<\infty$ there is a constant $C$, depending only on $T,\gamma,c_0,C_0$, such that
\begin{equation}
\sup_{0\le t\le T}H_N(F_t^{N,h}\,|\,f_t^{\otimes N})\le C(N^{-1}+h).
\label{eq:entropy-rate}
\end{equation}
\end{theorem}

By Guillen--Silvestre~\cite[Theorems 1.1--1.2]{GS}, these initial data give a unique global classical solution with conserved mass, momentum, and energy.

\begin{remark}\label{rem:marginal-rate}
Let $F_t^{k|N,h}$ denote the marginal density of $k$ particles.
For $1\le k\le N$, Pinsker's inequality and superadditivity of relative entropy with respect to a product measure give
\[
\sup_{0\le t\le T}\|F_t^{k|N,h}-f_t^{\otimes k}\|_{L^1(\mathbb{R}^{3k})}
\le C_T\sqrt{k(N^{-1}+h)}.
\]
\end{remark}

\begin{remark}\label{rem:grazing-limit}
Fix $N$ and let $h\downarrow0$.
By the grazing-collision limit~\cite[Proposition 7.1]{Du} and the weak lower semicontinuity of relative entropy, the density $F_t^N$ of the limiting particle diffusion satisfies, for every $\gamma\in[-3,-2]$,
\[
\sup_{0\le t\le T}H_N(F_t^N\,|\,f_t^{\otimes N})\le C_TN^{-1}.
\]
For $\gamma=-3$, the bound may apply to the particle diffusion of Feng--Wang~\cite{FW2} after rescaling velocity and time.
\end{remark}

\begin{remark}\label{rem:uniform-in-time}
For $\gamma=-3$, set $\delta=N^{-1}+h$.
The reference bounds are uniform in time by Feng--Wang~\cite[Proposition~1.6]{FW2}.
Lemma~\ref{lem:particle-information} bounds the fourth-moment contribution to \eqref{eq:entropy-after-absorption} by $Ch(1+t)$.
Grönwall's inequality and removal of the energy cutoff then give $\sup_{0\le t\le s}H_N(F_t^{N,h}\,|\,f_t^{\otimes N})\le Ce^{Cs}\delta$.
The MBC dynamics preserves $M^{\otimes N}$, where $M(v)=(3/(2\pi))^{3/2}e^{-3|v|^2/2}$ is the Maxwellian with the same mass, momentum, and energy as $f_0$.
Thus entropy relative to $M^{\otimes N}$ is non-increasing.
The comparison argument of Feng--Wang~\cite[Lemmas 6.1--6.2]{FW2} bounds the entropy relative to $f_t^{\otimes N}$ at $t\ge s$ by $C H_N(F_s^{N,h}\,|\,f_s^{\otimes N})+Ce^{-cs^{2/5}}$.
Taking $s=\varepsilon\log(e+\delta^{-1})$ with $\varepsilon>0$ sufficiently small gives
\[
\sup_{t\ge0}H_N(F_t^{N,h}\,|\,f_t^{\otimes N})\le C\exp\big[-c\big(\log(e+\delta^{-1})\big)^{2/5}\big].
\]
We expect that a uniform-in-time estimate can also be obtained for $-3<\gamma\le-2$.
\end{remark}

To approximating the Landau equation by particles, one approach  is to study the mean-field limit of a continuous particle diffusion that models the cumulative effect of grazing collisions.
Fontbona--Guérin--Méléard~\cite{FGM} constructed a coupling by optimal transport and obtained a convergence rate for Landau-type particle diffusions with Lipschitz coefficients.
For Maxwellian molecules, Carrapatoso~\cite{Car} established uniform-in-time quantitative propagation of chaos and entropic chaos for a conservative diffusion.
Fournier--Hauray~\cite{FH} treated moderately soft potentials, obtaining quantitative coupling estimates when $-1<\gamma<0$ and proving qualitative propagation of chaos when $-2<\gamma\le-1$.
Fournier--Guillin~\cite{FG} obtained quantitative convergence for conservative particle diffusions for Maxwellian molecules and hard potentials.
In the Coulomb case, Miot--Pulvirenti--Saffirio~\cite{MPS} and Carrillo--Guo~\cite{CG} showed that subsequential limits of the marginals solve the Landau hierarchy for regularized and unregularized particle diffusions, respectively.
Feng--Wang~\cite{FW1} proved propagation of chaos for the conservative diffusion by a duality method, first for the Coulomb case and then for the full range $\gamma\in[-3,1]$.
For $\gamma\in[-3,-2]$, Tabary~\cite{Tab} proved path-space convergence of the empirical measure for diffusions with $N$-dependent regularization by combining tightness and uniqueness.

Another approach returns to Kac's original idea~\cite{Kac} of approximating a kinetic equation by a system of particles undergoing random binary collisions.
For a Landau-type equation with uniformly elliptic coefficients, Du--Li~\cite{DL} proposed a random pairing model and obtained a per-particle relative entropy bound of $C_T(N^{-1}+\tau)$ by deriving Li--Yau-type estimates for the logarithmic gradient of the reference solution, where $\tau$ is the pairing step size.
Du--Li--Xie--Yu~\cite{DLXY} constructed a conservative scheme that updates all pairs in a random matching at each time step using spherical Brownian motion.
For this scheme in the three-dimensional Maxwellian case, Carrillo--Huang--Li~\cite{CHL} proved, for even $N$ and under their initial-data assumptions, that at each grid time the expected squared $W_1$ distance between the empirical measure and the Landau solution is bounded by $C_T(N^{-1/2}+\tau^2)$.
For the MBC process studied here, our previous work~\cite{Du} established qualitative propagation of chaos in the joint mean-field and grazing-collision limit for all $\gamma\in[-3,1]$.

Relative entropy gives a quantitative comparison between the joint law of a particle diffusion and the tensorized Landau solution.
Carrillo--Guo--Jabin~\cite{CGJ} obtained such an estimate for uniformly elliptic Landau-type equations on the torus.
For Maxwellian molecules, Carrillo--Feng--Guo--Jabin--Wang~\cite{CFGJW} and Feng--Liu--Wang~\cite{FLW} both obtained a finite-time per-particle relative entropy bound of order $N^{-1/2}$, for a Nanbu-type diffusion and a conservative Kac diffusion, respectively.
Under an additional assumption on the initial density, Feng--Liu--Wang~\cite{FLW} also obtained a uniform-in-time bound.
More recently, Feng--Wang~\cite{FW2} proved a finite-time per-particle relative entropy bound of $CN^{-1}\exp(Ct\sqrt{\log N})$ and a uniform-in-time bound of $C\exp[-c(\log N)^{1/5}]$ for the conservative Coulomb diffusion.
Motivated by their work, we establish a per-particle relative entropy bound of $C_T(N^{-1}+h)$ on finite time intervals for the MBC process with $\gamma\in[-3,-2]$.

\medskip

The proof adapts the relative entropy framework of Feng--Wang~\cite{FW2} to the MBC process and uses the identity~\eqref{eq:four-entropy-terms} to estimate the time derivative of the relative entropy.
Our estimates for the reference density $f_t$ rely on the global regularity theory and the monotonicity of the Fisher information proved by Guillen--Silvestre~\cite{GS}.
For the logarithmic derivatives of $f_t$, Proposition~\ref{prop:reference-estimates} uses Feng--Wang~\cite[Proposition 1.6]{FW2} in the Coulomb case and extends the Bernstein argument to $-3<\gamma\le-2$.

We strengthen two estimates from Feng--Wang's treatment of the empirical flux.
First, Lemma~\ref{lem:coercivity} retains a nonnegative tangential term in their expansion of the dissipation~\cite[Proposition 5.8]{FW2};
in the Coulomb case, this helps reduce the velocity weight on the squared tangential flux discrepancy from $\langle v_i\rangle^3$ to $\langle v_i\rangle$.
Second, Lemma~\ref{lem:flux-concentration} uses this sharper weight and our partition of particle pairs by relative speed and by occupancy of dyadic high-speed bands to control the fluctuations of the empirical flux.
The resulting mean-square estimate has a constant independent of $N$, whereas the corresponding bound in~\cite[Lemma 5.11]{FW2} contains a cutoff factor $R$ of order $\sqrt{\log N}$.
These refinements give the $N^{-1}$ contribution to \eqref{eq:entropy-rate} and, in the grazing limit, the sharper finite-time bound $C_TN^{-1}$ for the Coulomb diffusion obtained from the MBC process under our initial assumptions (Remark~\ref{rem:grazing-limit}).

\medskip

The rest of the paper is organized as follows.
Section~\ref{sec:proof-strategy} begins by differentiating the relative entropy under a bound on the initial energy.
Subsections~\ref{sec:drift-absorption} and~\ref{sec:dissipation-absorption} estimate the drift error and the term involving the empirical flux, respectively.
Subsection~\ref{sec:combine-estimates} substitutes both estimates into the relative entropy derivative to obtain the rate under the energy bound.
Subsection~\ref{sec:main-proof} uses conservation of energy to apply this estimate to the product initial law.
Section~\ref{sec:lemma-proofs} establishes the auxiliary estimates used in the proof.

\subsection*{Acknowledgment}
This work was financially supported by the National Natural Science Foundation of China (42450269, 12222103) and by LMNS at Fudan University.

\subsection*{AI disclosure}
GPT-6.2 assisted in developing the proofs at the level of a coauthor.
The author proposed the model, set the research objectives, designed the overall proof strategy, and structured the paper.
The author also devised the main ideas that led to a sharper convergence rate than that obtained by Feng--Wang~\cite{FW2}.
GPT-6.2 helped review the relevant literature, identified techniques in~\cite{FW2} that could be adapted to the present model, drafted the proofs of most of the lemmas, and helped write the manuscript and correct errors.
The author takes full responsibility for the entire content of the paper.

\section{Proof of the main theorem}\label{sec:proof-strategy}

\subsection{Time derivative of the relative entropy}\label{sec:entropy-derivative}

We prove the main theorem by estimating the time derivative of the relative entropy.

The particle system starts from an exchangeable probability density $F_{0}$, and we denote its density at time $t$ by $F_{t}=F^{N,h}_{t}$.
We temporarily assume that $F_{0}$ is supported on $\{E_{N}\le KN\}$, where $E_{N}(\bm{v})=\sum^{N}_{i=1}\langle v_{i}\rangle^{2}$ and $K$ is independent of $N$ and $h$.
Since every collision conserves energy, $F_{t}$ remains supported on the same set.
Fix $T<\infty$ and $\gamma\in[-3,-2]$.
Below, $C$ and $c$ denote positive constants that may change from line to line and, unless otherwise specified, may depend on $T,\gamma,c_{0},C_{0},K$ and the uniform bounds on the initial Fisher information and moments.
They are independent of $N$ and $h$.

\smallskip

For a colliding pair $\{i,j\}$, write
\[
u_{ij}=\frac{v_{i}+v_{j}}{2},\qquad z_{ij}=v_{i}-v_{j},\qquad r_{ij}=|z_{ij}|.
\]
Write $D_{ij}=\nabla_{v_{i}}-\nabla_{v_{j}}$.
During a collision, $u_{ij}$, $r_{ij}>0$, and all other particle velocities remain fixed, while the relative direction $e_{ij}=z_{ij}/r_{ij}$ moves on the unit sphere.
We call this sphere the $(i,j)$-angular fiber, or simply the angular fiber, and write $\nabla_{e_{ij}}$ for the spherical gradient and $\mathrm{d}e_{ij}$ for the surface measure.
Statements about the restriction of a density to an angular fiber are understood for almost every choice of $u_{ij},r_{ij}$ and the remaining velocities.
The generator for the colliding pair and the generator for the full system are
\begin{equation}
A_{ij}=\frac{1}{4}D_{ij}\cdot(a(z_{ij})D_{ij})=r^{\gamma}_{ij}\Delta_{\mathbb{S}^{2}},\qquad L^{N,h}=\frac{2}{h(N-1)}\sum_{i<j}(e^{hA_{ij}}-I).\label{eq:particle-generator}
\end{equation}
On each angular fiber, the virtual collision time $s$ and the time parameter of the heat semigroup on the unit sphere differ by a factor of $r^{\gamma}_{ij}$, so
\[
P^{ij}_{s}=e^{sA_{ij}}=e^{sr^{\gamma}_{ij}\Delta_{\mathbb{S}^{2}}},\qquad0\le s\le h.
\]
Here $s$ is the virtual time that describes one rotation, and the particle system carries out the full update according to $P^{ij}_{h}$ at the jump time.
The spherical heat semigroup is reversible with respect to surface measure, and the radial factor of Lebesgue measure is independent of $e_{ij}$, so $P^{ij}_{s}$ is also reversible with respect to Lebesgue measure.
The generator of the particle system sums over all unordered pairs, so its semigroup preserves exchangeability.

For the reference Landau equation, we define the pairwise flux kernel and the one-particle flux by
\begin{equation}
\begin{aligned}\mathcal{J}_{t}(v,w) & =a(v-w)\big(\nabla\log f_{t}(v)-\nabla\log f_{t}(w)\big),\\
J_{t}(v) & =\int_{\mathbb{R}^{3}}\mathcal{J}_{t}(v,w)f_{t}(w)\,\mathrm{d}w.
\end{aligned}
\label{eq:reference-flux}
\end{equation}
On the diagonal, set $\mathcal{J}_{t}(v,v)=0$.
The kernel $\mathcal{J}_{t}$ is antisymmetric and satisfies $(v-w)\cdot\mathcal{J}_{t}(v,w)=0$.

With this setup, the particle density $F_{t}=F^{N,h}_{t}$ and the reference product density $G_{t}=f^{\otimes N}_{t}$ satisfy
\begin{equation}
\partial_{t}F_{t}=L^{N,h}F_{t},\qquad\partial_{t}G_{t}=\frac{1}{2}\sum^{N}_{i=1}\nabla_{v_{i}}\cdot\big(G_{t}J_{t}(v_{i})\big).\label{eq:two-density-equations}
\end{equation}
The quantity we want to estimate is
\[
H(t)=H_{N}(F_{t}\,|\,G_{t}).
\]
It suffices to establish the integral inequality
\[
H(t)\le H(0)+C\int_{0}^{t}H(s)\,\mathrm{d}s+C\big(N^{-1}+h\big)
\qquad (0\le t\le T).
\]
Grönwall's inequality then gives $H(t)\le e^{CT}\big(H(0)+C(N^{-1}+h)\big)$.
To this end, we first split the entropy derivative into four terms.
Unless otherwise specified, integrals in $\bm{v}$ are taken over $\mathbb{R}^{3N}$.
\begin{lemma}
\label{lem:collision-entropy}
Suppose that the initial density $F_{0}$ is supported on $\{E_{N}\le KN\}$ and that $I(F_{0})=4\int|\nabla\sqrt{F_{0}}|^{2}\,\mathrm{d}\bm{v}<\infty$.
Assume that there exist a bounded nonnegative function $\rho(\bm{v})$ depending only on $E_{N}(\bm{v})$ and positive constants $c_{\rho},C_{\rho}$ such that
\[
c_{\rho}\rho\le F_{0}\le C_{\rho}\rho\qquad\text{almost everywhere}.
\]
Then $H$ is absolutely continuous on $[0,T]$, and for almost every $t\in(0,T)$,
\begin{equation}
\begin{aligned}H'(t)\,= & -\frac{2}{hN(N-1)}\sum_{i<j}\int P^{ij}_{h}F_{t}\log\frac{P^{ij}_{h}F_{t}}{F_{t}}\,\mathrm{d}\bm{v}\\
 & -\frac{2}{hN(N-1)}\sum_{i<j}\int^{h}_{0}\int r^{\gamma}_{ij}P^{ij}_{s}F_{t}\bigg|\nabla_{e_{ij}}\log\frac{P^{ij}_{s}F_{t}}{G_{t}}\bigg|^{2}\,\mathrm{d}\bm{v}\,\mathrm{d}s\\
 & +\frac{2}{hN(N-1)}\sum_{i<j}\int^{h}_{0}\int(P^{ij}_{s}F_{t}-F_{t})\frac{A_{ij}G_{t}}{G_{t}}\,\mathrm{d}\bm{v}\,\mathrm{d}s\\
 & -\frac{1}{2N}\sum_{i}\int F_{t}\nabla_{v_{i}}\log\frac{F_{t}}{G_{t}}\cdot\bigg(\frac{1}{N-1}\sum_{j:j\ne i}\mathcal{J}_{t}(v_{i},v_{j})-J_{t}(v_{i})\bigg)\,\mathrm{d}\bm{v}\\
=: & \ \Theta_{1}+\Theta_{2}+\Theta_{3}+\Theta_{4}.
\end{aligned}
\label{eq:four-entropy-terms}
\end{equation}
On a fiber of zero mass, the endpoint entropy and the angular dissipation are taken to be zero.
Here $F_{t}\nabla_{v_{i}}\log(F_{t}/G_{t})$ is understood as $\nabla_{v_{i}}F_{t}-F_{t}\nabla_{v_{i}}\log G_{t}$, with the derivative of $F_{t}$ taken in the weak sense.
\end{lemma}

\begin{remark}\label{rem:entropy-terms}
The endpoint relative entropy term $\Theta_{1}$ and the within-collision dissipation term $\Theta_{2}$ are both nonpositive and contribute favorably to the estimate.
The term $\Theta_{3}$ is the drift error, and $\Theta_{4}$ is the pairing of the empirical flux discrepancy with the pre-collision relative logarithmic gradient.
Estimating $\Theta_{3}$ uses the endpoint relative entropy, and estimating $\Theta_{4}$ requires the pre-collision dissipation.
When we combine the two estimates, we recover this dissipation from $\Theta_{2}$.
The two-sided comparison of the initial density is used only to differentiate the entropy, and the final estimate is independent of $c_{\rho}$ and $C_{\rho}$.
\end{remark}

\begin{proof}[Proof of Lemma~\ref{lem:collision-entropy}]
Since $\rho$ depends only on the energy, both the particle semigroup and the pair semigroup preserve $\rho$.
By order preservation,
\[
c_{\rho}\rho\le F_{t}\le C_{\rho}\rho,\qquad c_{\rho}\rho\le P^{ij}_{s}F_{t}\le C_{\rho}\rho.
\]
In particular, the ratio of the endpoint densities satisfies
\[
\frac{c_{\rho}}{C_{\rho}}\le\frac{P^{ij}_{h}F_{t}}{F_{t}}\le\frac{C_{\rho}}{c_{\rho}}\quad\text{on }\{\rho>0\}.
\]
The corresponding entropy integrals are taken to be zero on $\{\rho=0\}$.
For fixed $N$ and $h$, the particle equation \eqref{eq:two-density-equations} and the above comparison give
\[
|\partial_{t}F_{t}|\le\frac{2NC_{\rho}}{h}\rho,\qquad|\log F_{t}-\log\rho|\le\max\{|\log c_{\rho}|,|\log C_{\rho}|\}\quad\text{on }\{\rho>0\}.
\]
Since $\rho$ is bounded and has bounded support, $\rho(1+|\log\rho|)$ is integrable.
The Gaussian bounds and the bound on the time derivative of the reference solution imply that $\log G_{t}$ and $\partial_{t}\log G_{t}$ are bounded on this energy support.
Thus $H$ is absolutely continuous.
Differentiating under the integral and using mass conservation to cancel $\int\partial_{t}F_{t}\,\mathrm{d}\bm{v}$, we obtain
\[
H'(t)=\frac{1}{N}\int(L^{N,h}F_{t})\log\frac{F_{t}}{G_{t}}\,\mathrm{d}\bm{v}-\frac{1}{N}\int F_{t}\partial_{t}\log G_{t}\,\mathrm{d}\bm{v}.
\]

For the particle jump term, fix the system time $t$ and the pair $\{i,j\}$.
The reference density $G_{t}$ is held fixed during the virtual collision time.
On each angular fiber of positive mass, $P^{ij}_{s}F_{t}$ preserves mass.
Differentiating for $s>0$ and integrating by parts on the sphere, we get
\[
\begin{aligned} & \frac{\mathrm{d}}{\mathrm{d}s}\int_{\mathbb{S}^{2}}P^{ij}_{s}F_{t}\log\frac{P^{ij}_{s}F_{t}}{G_{t}}\,\mathrm{d}e_{ij}\\
 & =-r^{\gamma}_{ij}\int_{\mathbb{S}^{2}}\nabla_{e_{ij}}(P^{ij}_{s}F_{t})\cdot\nabla_{e_{ij}}\log\frac{P^{ij}_{s}F_{t}}{G_{t}}\,\mathrm{d}e_{ij}\\
 & =-r^{\gamma}_{ij}\int_{\mathbb{S}^{2}}P^{ij}_{s}F_{t}\bigg|\nabla_{e_{ij}}\log\frac{P^{ij}_{s}F_{t}}{G_{t}}\bigg|^{2}\,\mathrm{d}e_{ij}+\int_{\mathbb{S}^{2}}P^{ij}_{s}F_{t}\frac{A_{ij}G_{t}}{G_{t}}\,\mathrm{d}e_{ij}.
\end{aligned}
\]
We first integrate from $\varepsilon$ to $h$ and then let $\varepsilon\downarrow0$.
On each fiber of positive mass, $\rho$ is a positive constant, so the two-sided bounds above and $P^{ij}_{\varepsilon}F_t\to F_t$ in $L^1(\mathbb S^2)$ give convergence of the relative entropy at the lower endpoint.
At the upper endpoint we use
\[
\log\frac{P^{ij}_{h}F_{t}}{G_{t}}=\log\frac{F_{t}}{G_{t}}+\log\frac{P^{ij}_{h}F_{t}}{F_{t}}.
\]
On the bounded energy support, $|A_{ij}G_t/G_t|\le C_{N,K,T}r_{ij}^{\gamma+2}$ by \eqref{eq:angular-bounds}, and $r_{ij}^{\gamma+2}$ is locally integrable in $z_{ij}$.
The pair densities are bounded, so the drift is integrable and Tonelli's theorem applies to the nonnegative dissipation.
Integration over the remaining variables gives the single-pair entropy identity
\begin{equation}
\begin{aligned} & \frac{1}{h}\int(P^{ij}_{h}F_{t}-F_{t})\log\frac{F_{t}}{G_{t}}\,\mathrm{d}\bm{v}\\
 & =-\frac{1}{h}\int^{h}_{0}\int r^{\gamma}_{ij}P^{ij}_{s}F_{t}\bigg|\nabla_{e_{ij}}\log\frac{P^{ij}_{s}F_{t}}{G_{t}}\bigg|^{2}\,\mathrm{d}\bm{v}\,\mathrm{d}s\\
 & \quad+\frac{1}{h}\int^{h}_{0}\int P^{ij}_{s}F_{t}\frac{A_{ij}G_{t}}{G_{t}}\,\mathrm{d}\bm{v}\,\mathrm{d}s-\frac{1}{h}\int P^{ij}_{h}F_{t}\log\frac{P^{ij}_{h}F_{t}}{F_{t}}\,\mathrm{d}\bm{v}.
\end{aligned}
\label{eq:collision-entropy}
\end{equation}

Multiply \eqref{eq:collision-entropy} by $\frac{2}{N(N-1)}$ and sum over unordered pairs.
The endpoint relative entropy and the within-collision dissipation give $\Theta_{1}$ and $\Theta_{2}$, respectively.
In the drift term, we split $P^{ij}_{s}F_{t}$ into $P^{ij}_{s}F_{t}-F_{t}$ and $F_{t}$, the first part giving $\Theta_{3}$.
By \eqref{eq:particle-generator} and \eqref{eq:reference-flux},
\[
4A_{ij}G_{t}=D_{ij}\cdot\big(G_{t}\mathcal{J}_{t}(v_{i},v_{j})\big).
\]
Integrating by parts gives
\[
\begin{aligned}\frac{2}{N(N-1)}\sum_{i<j}\int F_{t}\frac{A_{ij}G_{t}}{G_{t}}\,\mathrm{d}\bm{v} & =-\frac{1}{2N}\sum_{i}\int F_{t}\nabla_{v_{i}}\log\frac{F_{t}}{G_{t}}\cdot\frac{1}{N-1}\sum_{j\ne i}\mathcal{J}_{t}(v_{i},v_{j})\,\mathrm{d}\bm{v},\\
-\frac{1}{N}\int F_{t}\partial_{t}\log G_{t}\,\mathrm{d}\bm{v} & =\frac{1}{2N}\sum_{i}\int F_{t}\nabla_{v_{i}}\log\frac{F_{t}}{G_{t}}\cdot J_{t}(v_{i})\,\mathrm{d}\bm{v}.
\end{aligned}
\]
Adding the two lines gives $\Theta_{4}$.
The integrations by parts above also hold for weak derivatives.
The particle Fisher information satisfies $I(F_{t})\le I(F_{0})$ \cite[Proposition 2.3]{Du}, so $\nabla F_{t}$ is integrable.
This completes the proof.
\end{proof}

\subsection{Estimating the drift error}\label{sec:drift-absorption}

In \eqref{eq:four-entropy-terms}, $\Theta_{3}$ pairs the difference between the density averaged over the collision time and the pre-collision density with $A_{ij}G_{t}/G_{t}$.
We first estimate the pairing on the angular fiber and then integrate over the remaining variables.
The corresponding measure decomposition is
\[
\mathrm{d}\bm{v}=\mathrm{d}e_{ij}\,\mathrm{d}\mu_{ij},\qquad\mathrm{d}\mu_{ij}=r^{2}_{ij}\,\mathrm{d}r_{ij}\,\mathrm{d}u_{ij}\prod\nolimits_{k\notin\{i,j\}}\mathrm{d}v_{k}.
\]
We control the pairing by the difference between the densities at the two endpoints of the collision, using Pinsker's inequality, the Cauchy--Schwarz inequality, and Young's inequality in succession.
This gives
\begin{equation}
\begin{aligned}
\Theta_{3} 
& = \frac{2}{hN(N-1)}\sum_{i<j}\int^{h}_{0}\int(P^{ij}_{s}F_{t}-F_{t})\frac{A_{ij}G_{t}}{G_{t}}\,\mathrm{d}\bm{v}\,\mathrm{d}s\\
& \le\frac{C}{N(N-1)}\sum_{i<j}\int\|P^{ij}_{h}F_{t}-F_{t}\|_{L^{1}(\mathbb{S}^{2})}\,\bigg\|\frac{A_{ij}G_{t}}{G_{t}}\bigg\|_{L^{\infty}(\mathbb{S}^{2})}\,\mathrm{d}\mu_{ij}\\
 & \le\frac{C}{N(N-1)}\sum_{i<j}\int\bigg\|\frac{A_{ij}G_{t}}{G_{t}}\bigg\|_{L^{\infty}(\mathbb{S}^{2})}\sqrt{\int_{\mathbb{S}^{2}}F_{t}\,\mathrm{d}e_{ij}\int_{\mathbb{S}^{2}}P^{ij}_{h}F_{t}\log\frac{P^{ij}_{h}F_{t}}{F_{t}}\,\mathrm{d}e_{ij}}\,\mathrm{d}\mu_{ij}\\
 & \le C\sqrt{-h\Theta_{1}} \cdot \bigg(\frac{1}{N(N-1)}\sum_{i<j}\int F_{t}\bigg\|\frac{A_{ij}G_{t}}{G_{t}}\bigg\|^{2}_{L^{\infty}(\mathbb{S}^{2})}\,\mathrm{d}\bm{v}\bigg)^{1/2}\\
 & \le-\frac{1}{2}\Theta_{1}+\frac{Ch}{N(N-1)}\sum_{i<j}\int F_{t}\bigg\|\frac{A_{ij}G_{t}}{G_{t}}\bigg\|^{2}_{L^{\infty}(\mathbb{S}^{2})}\,\mathrm{d}\bm{v},
\end{aligned}
\label{eq:endpoint-entropy}
\end{equation}
where the second line actually uses the following lemma.
\begin{lemma}
\label{lem:endpoint-absorption}
On an angular fiber with positive relative speed, for every bounded continuous function $B$,
\[
\bigg|\int_{\mathbb{S}^{2}}\bigg(\frac{1}{h}\int^{h}_{0}P^{ij}_{s}F_{t}\,\mathrm{d}s-F_{t}\bigg)B\,\mathrm{d}e_{ij}\bigg|\le C\|B\|_{\infty}\|P^{ij}_{h}F_{t}-F_{t}\|_{L^{1}(\mathbb{S}^{2})}.
\]
The constant $C$ is independent of $h$ and $r_{ij}$.
\end{lemma}

\begin{proof}
On each fiber with $r_{ij}>0$, the collision semigroup $P^{ij}_{s}$ is the spherical heat semigroup at time $sr_{ij}^{\gamma}$.
Applying Lemma~\ref{lem:heat-increments} for $0\le s\le h$ gives
\[
\begin{aligned}
\bigg|\frac{1}{h}\int_0^h\int_{\mathbb S^2}(P_s^{ij}F_t-F_t)B\,\mathrm{d}e_{ij}\,\mathrm{d}s\bigg|
&\le\frac{\|B\|_\infty}{h}\int_0^h\|P_s^{ij}F_t-F_t\|_{L^1(\mathbb S^2)}\,\mathrm{d}s\\
&\le C\|B\|_\infty\|P_h^{ij}F_t-F_t\|_{L^1(\mathbb S^2)}.
\end{aligned}
\]
The lemma is proved.
\end{proof}

By \eqref{eq:endpoint-entropy}, part of $\Theta_{3}$ is absorbed by $\Theta_{1}$.
To estimate the remaining square term on the right-hand side, fix an angular fiber and set
\begin{equation}
U_{ij}:=1+|v_{i}|^{2}+|v_{j}|^{2},\qquad g_{ij}:=\log f_{t}(v_{i})+\log f_{t}(v_{j}).\label{eq:angular-data}
\end{equation}
Here $U_{ij}$ is constant along the fiber, and $g_{ij}$ and $\log G_{t}$ differ only by a quantity independent of the angular variable.

We need the following estimates for the solution to the Landau equation.
\begin{proposition}
\label{prop:reference-estimates}
Fix $\gamma\in[-3,-2]$ and let $f_t$ be the solution to \eqref{eq:landau} with $f_0$ as in Theorem~\ref{thm:entropy-rate}.
For $t\in[0,T]$, with $c_T,C_T>0$ depending only on $T,\gamma,c_0,C_0$, we have
\[
\begin{gathered}
c_{T}e^{-C_{T}|v|^{2}}\le f_{t}(v)\le C_{T}e^{-c_{T}|v|^{2}},\\
|\nabla\log f_{t}(v)|\le C_{T}\langle v\rangle,\qquad|\nabla^{2}\log f_{t}(v)|\le C_{T}\langle v\rangle^{2}.
\end{gathered}
\]
\end{proposition}
Proposition~\ref{prop:reference-estimates} is proved in Subsection~\ref{sec:reference-solution-proof}.

Differentiating $g_{ij}$ from \eqref{eq:angular-data} along the sphere lets us apply these two spatial derivative bounds to the drift term.
We write $\mathcal{I}_{ij}(q)$ for the angular relative Fisher information density of $q$ with respect to $G_t$, weighted by $r_{ij}^{\gamma}$.
We also denote the drift coefficient by $\Phi_{ij}$.
\begin{equation}
\mathcal{I}_{ij}(q):=r^{\gamma}_{ij}q\bigg|\nabla_{e_{ij}}\log\frac{q}{G_{t}}\bigg|^{2},\qquad\Phi_{ij}:=\frac{A_{ij}G_{t}}{G_{t}}=A_{ij}g_{ij}+r^{\gamma}_{ij}|\nabla_{e_{ij}}g_{ij}|^{2}.\label{eq:relative-dissipation-and-drift}
\end{equation}
For a nonnegative density $q$ with $\sqrt q\in H^1(\mathbb S^2)$, we interpret the first expression as $4r_{ij}^{\gamma}G_t|\nabla_{e_{ij}}\sqrt{q/G_t}|^2$.

\begin{lemma}
\label{lem:angular-bounds}
On each angular fiber with positive relative speed, the drift coefficient $\Phi_{ij}$ and the angular derivatives of $g_{ij}$ satisfy
\begin{equation}
|\nabla_{e_{ij}}g_{ij}|\le Cr_{ij}\min(r_{ij}U_{ij},\sqrt{U_{ij}}),\qquad|A_{ij}g_{ij}|+|\Phi_{ij}|\le Cr^{\gamma+2}_{ij}U_{ij}.\label{eq:angular-bounds}
\end{equation}
For every $0<s\le h$, the integral along that angular fiber of the corresponding drift plus negative dissipation in the single-pair entropy identity \eqref{eq:collision-entropy}, namely $P^{ij}_{s}F_{t}\Phi_{ij}-\mathcal{I}_{ij}(P^{ij}_{s}F_{t})$, is at most
\[
C\min(r^{\gamma+4}_{ij}U^{2}_{ij},r^{\gamma+2}_{ij}U_{ij})\int F_{t}\,\mathrm{d}e_{ij}.
\]
\end{lemma}

\begin{proof}
By \eqref{eq:angular-data} and the identities $v_{i}=u_{ij}+r_{ij}e_{ij}/2$ and $v_{j}=u_{ij}-r_{ij}e_{ij}/2$, we have
\[
\begin{aligned}\nabla_{e_{ij}}g_{ij} & =\frac{r_{ij}}{2}(I-e_{ij}\otimes e_{ij})(\nabla\log f_{t}(v_{i})-\nabla\log f_{t}(v_{j})),\\
\Delta_{e_{ij}}g_{ij} & =\frac{r^{2}_{ij}}{4}(I-e_{ij}\otimes e_{ij}):\big(\nabla^{2}\log f_{t}(v_{i})+\nabla^{2}\log f_{t}(v_{j})\big)\\
 & \quad-r_{ij}e_{ij}\cdot(\nabla\log f_{t}(v_{i})-\nabla\log f_{t}(v_{j})).
\end{aligned}
\]
The bound on the first derivative in Proposition~\ref{prop:reference-estimates} directly controls the difference between the gradients at the two points.
The other bound comes from integrating the second derivative along the segment from $w$ to $v$.
Together, these give, for any $v,w\in\mathbb{R}^{3}$,
\begin{equation}
|\nabla\log f_{t}(v)-\nabla\log f_{t}(w)|\le C\min\big\{\langle v\rangle+\langle w\rangle,\ |v-w|\big(\langle v\rangle^{2}+\langle w\rangle^{2}\big)\big\}.\label{eq:reference-gradient-increment}
\end{equation}
Take $v=v_{i}$ and $w=v_{j}$.
Substituting this bound for the gradient difference and the second derivative bound into the spherical derivative formulas, and then using \eqref{eq:relative-dissipation-and-drift}, gives \eqref{eq:angular-bounds}.

\smallskip

For the sum of the drift and the negative dissipation, we integrate by parts on the sphere to write it as
\[
r^{\gamma}_{ij}\int_{\mathbb{S}^{2}}P^{ij}_{s}F_{t}\big(-|\nabla_{e_{ij}}\log(P^{ij}_{s}F_{t})|^{2}+\nabla_{e_{ij}}\log(P^{ij}_{s}F_{t})\cdot\nabla_{e_{ij}}g_{ij}\big)\,\mathrm{d}e_{ij}.
\]
By $-|a|^{2}+a\cdot b\le|b|^{2}/4$, we only need to estimate $r^{\gamma}_{ij}|\nabla_{e_{ij}}g_{ij}|^{2}$.
Applying \eqref{eq:angular-bounds} and using conservation of fiber mass under the pair evolution gives the stated bound.
Fibers of zero mass contribute zero.
This completes the proof.
\end{proof}
By Lemma \ref{lem:angular-bounds}, the square of the drift coefficient in \eqref{eq:endpoint-entropy} satisfies
\begin{equation}
\bigg\|\frac{A_{ij}G_{t}}{G_{t}}\bigg\|^{2}_{L^{\infty}(\mathbb{S}^{2})}=\|\Phi_{ij}\|^{2}_{L^{\infty}(\mathbb{S}^{2})}\le Cr^{2\gamma+4}_{ij}U^{2}_{ij}.\label{eq:drift-square-bound}
\end{equation}
Thus, apart from the prefactor $Ch$, the last term in \eqref{eq:endpoint-entropy} is bounded by
\begin{equation}
\frac{1}{N(N-1)}\sum_{i<j}\int F_{t}r^{2\gamma+4}_{ij}U^{2}_{ij}\,\mathrm{d}\bm{v}.\label{eq:pair-weight-average}
\end{equation}

\smallskip

\textbf{Partition of particle pairs.} To determine which pairs to retain in \eqref{eq:pair-weight-average}, we first split the pairs at a relative speed threshold $r_0\in(0,1]$.
We use the threshold from Lemma~\ref{lem:coercivity} so that the pairs with $r_{ij}\ge r_0$ alone provide the dissipation lower bound needed to estimate the empirical flux term.
This threshold depends only on $T,\gamma,c_0,C_0$.
For nearby pairs, Hardy's inequality controls the singular factor $r_{ij}^{2\gamma+4}$, and we use velocity bands to account for the growth of $U_{ij}^{2}$.
For integers $\ell\ge0$, define the velocity bands, their occupancy numbers, and the events that a band is crowded by
\begin{equation}
B_{\ell}=\{v:2^{\ell-2}\le\langle v\rangle\le2^{\ell+2}\},\qquad k_{\ell}=\#\{i:v_{i}\in B_{\ell}\},\qquad \mathcal{C}_{\ell}=\{k_{\ell}>2^{-4\ell}N\}.\label{eq:speed-band-occupancy}
\end{equation}
Take a sufficiently large integer $\ell_{0}$ as given by Lemma~\ref{lem:occupancy}.
For each nearby pair, take the unique index $\ell\ge0$ such that $2^{\ell}\le\sqrt{U_{ij}}<2^{\ell+1}$.
For this pair, $U_{ij}^{2}$ is of order $2^{4\ell}$.
For each particle pair we define the selection indicator
\begin{equation}
m_{ij}=\begin{cases}
0, & r_{ij}<r_{0},\quad2^{\ell}\le\sqrt{U_{ij}}<2^{\ell+1},\quad\bm{v}\in \mathcal{C}_{\ell}\quad(\exists\,\ell\ge\ell_{0}),\\
1, & \text{otherwise}.
\end{cases}\label{eq:pair-selection}
\end{equation}
This gives four classes of particle pairs.
\begin{enumerate}
\item \textbf{Well-separated pairs} ($r_{ij}\ge r_{0}$). The fourth moment controls their contribution.
\item \textbf{Nearby pairs at low speeds} ($r_{ij}<r_{0}$ and $\ell<\ell_{0}$). The factor $U_{ij}^{2}$ is bounded, so Hardy's inequality controls their contribution by the Fisher information.
\item \textbf{Nearby pairs in sparsely occupied high-speed bands} ($r_{ij}<r_{0}$, $\ell\ge\ell_{0}$, and $\bm{v}\notin \mathcal{C}_{\ell}$).
The bound $k_{\ell}\le 2^{-4\ell}N$ offsets the factor of order $2^{4\ell}$ in $U_{ij}^{2}$ when we sum the Hardy estimates over neighbors.
\item \textbf{Nearby pairs in crowded high-speed bands} ($r_{ij}<r_{0}$, $\ell\ge\ell_{0}$, and $\bm{v}\in \mathcal{C}_{\ell}$).
We estimate the drift and the negative dissipation together, bound the number of pairs in each band by $k_{\ell}^{2}$, and use the variational inequality for relative entropy.
\end{enumerate}
The first three classes have $m_{ij}=1$.
Lemma~\ref{lem:weighted-hardy} bounds their contribution to \eqref{eq:pair-weight-average} by the Fisher information and the average fourth moment, which are bounded on $[0,T]$ by Lemma~\ref{lem:particle-information}.
The fourth class has $m_{ij}=0$, and Lemma~\ref{lem:occupancy} controls the weighted pair count used in its estimate.
\medskip

The next lemma shows that the selection indicator $m_{ij}$ is constant along each angular fiber, so it can be taken outside the angular integral.

\begin{lemma}
\label{lem:pair-cutoff-invariance}
The selection indicator $m_{ij}=m_{ji}$ is constant along the corresponding angular fiber.
\end{lemma}

\begin{proof}
Symmetry and the case $r_{ij}\ge r_{0}$ follow immediately from \eqref{eq:pair-selection}.
For a nearby pair, $r_{ij}$ and $U_{ij}$ are fixed along the fiber, and $|\langle v_{i}\rangle-\langle v_{j}\rangle|\le r_{ij}\le1$ puts both weights between $\sqrt{U_{ij}}/(2\sqrt{2})$ and $\sqrt{U_{ij}}$.
Thus both velocities stay in $B_{\ell}$, so $k_{\ell}$ and $m_{ij}$ are constant along the fiber.
\end{proof}
We first estimate the part of \eqref{eq:pair-weight-average} with $m_{ij}=1$.
Write the average fourth moment as
\begin{equation}
M_{4}(\bm{v})=\frac{1}{N}\sum^{N}_{i=1}|v_{i}|^{4}.\label{eq:fourth-moment-definition}
\end{equation}

\begin{lemma}
\label{lem:weighted-hardy}
Let $F$ be a probability density with finite Fisher information and fourth moment.
Then
\begin{equation}
\frac{1}{N^{2}}\sum_{i\ne j}\int F\,m_{ij}r^{2\gamma+4}_{ij}U^{2}_{ij}\,\mathrm{d}\bm{v}\le C_{r_{0},\ell_{0}}\bigg(1+\frac{I(F)}{N}+\int M_{4}F\,\mathrm{d}\bm{v}\bigg).\label{eq:weighted-hardy}
\end{equation}
\end{lemma}

\begin{proof}
We first consider the pairs with $r_{ij}\ge r_{0}$.
Since $2\gamma+4\le0$,
\[
r^{2\gamma+4}_{ij}U^{2}_{ij}\le C_{r_{0}}(1+|v_{i}|^{4}+|v_{j}|^{4}).
\]
Averaging over particle pairs gives the fourth moment term.

\smallskip

For all nearby pairs, since $r_{ij}<r_{0}\le1$ and $2\gamma+4\ge-2$, we have $r^{2\gamma+4}_{ij}\le r^{-2}_{ij}$.
Fixing all velocities except $v_{i}$ and applying the three-dimensional Hardy inequality centered at $v_{j}$ gives
\[
\int_{\mathbb{R}^{3}}\frac{|\psi(v_{i})|^{2}}{|v_{i}-v_{j}|^{2}}\,\mathrm{d}v_{i}\le4\int_{\mathbb{R}^{3}}|\nabla_{i}\psi(v_{i})|^{2}\,\mathrm{d}v_{i}.
\]
If the nearby pair lies in a velocity band with $\ell<\ell_{0}$, then $U^{2}_{ij}\le2^{4\ell_{0}}$.
Taking $\psi=\sqrt{F}$, summing over $i\ne j$, and dividing by $N^{2}$ bounds this part by $C_{\ell_{0}}I(F)/N$.

\smallskip

Finally, consider nearby pairs with $\ell\ge\ell_{0}$ in a band that is not crowded, so that $\bm{v}\notin \mathcal{C}_{\ell}$.
The condition $2^{\ell}\le\sqrt{U_{ij}}<2^{\ell+1}$ gives $U^{2}_{ij}\le16\cdot2^{4\ell}$, and both velocities belong to $B_{\ell}$.
Take a smooth function $0\le\phi\le1$ equal to $1$ on $[1/4,4]$, supported on $[1/8,8]$, and put $\phi_{\ell}(v)=\phi(2^{-\ell}\langle v\rangle)$.
To apply Hardy's inequality in $v_{i}$, we write $k^{(-i)}_{\ell}=\#\{j\ne i:v_{j}\in B_{\ell}\}$.
Retaining the pair implies $k^{(-i)}_{\ell}\le2^{-4\ell}N$, and this condition is independent of $v_{i}$.
For fixed $i$ and $\ell$, the contribution of the corresponding retained pairs before normalization is at most
\[
\begin{aligned} & 16\cdot2^{4\ell}\sum_{j\ne i}\int\mathbf{1}_{\{k^{(-i)}_{\ell}\le2^{-4\ell}N\}}\mathbf{1}_{\{v_{j}\in B_{\ell}\}}\frac{\phi_{\ell}(v_{i})^{2}F}{r^{2}_{ij}}\,\mathrm{d}\bm{v}\\
 & \quad\le64\cdot2^{4\ell}\int\mathbf{1}_{\{k^{(-i)}_{\ell}\le2^{-4\ell}N\}}k^{(-i)}_{\ell}|\nabla_{i}(\phi_{\ell}(v_{i})\sqrt{F})|^{2}\,\mathrm{d}\bm{v}\\
 & \quad\le64N\int|\nabla_{i}(\phi_{\ell}(v_{i})\sqrt{F})|^{2}\,\mathrm{d}\bm{v}.
\end{aligned}
\]
In the first inequality, apply Hardy's inequality to $\psi=\phi_{\ell}(v_{i})\sqrt{F}$.
The second inequality uses the restriction on $k^{(-i)}_{\ell}$.
The supports of the $\phi_{\ell}$ have finite overlap and $|\nabla\phi_{\ell}|\le C2^{-\ell}$, so
\[
\sum_{\ell\ge\ell_{0}}\int|\nabla_{i}(\phi_{\ell}(v_{i})\sqrt{F})|^{2}\,\mathrm{d}\bm{v}\le C\int(|\nabla_{i}\sqrt{F}|^{2}+F)\,\mathrm{d}\bm{v}.
\]
Summing over $i$ and dividing by $N^{2}$ gives \eqref{eq:weighted-hardy}.
This completes the proof.
\end{proof}
Next we control the Fisher information and the average fourth moment on the right-hand side of \eqref{eq:weighted-hardy}.
The following lemma also bounds the second-order directional information during the collision, which we will use to compare the two dissipations when we combine the four terms.
Let $e_{k}$ be the $k$th coordinate vector, and define the rotation fields and the corresponding second-order directional information on the angular fiber by
\begin{equation}
\mathcal{R}_{ij,k}=(e_{k}\times e_{ij})\cdot\nabla_{e_{ij}},\qquad K_{ij,\gamma}(F)=16\int r^{\gamma-2}_{ij}\sum^{3}_{k=1}\frac{|\mathcal{R}^{2}_{ij,k}F|^{2}}{F}\,\mathrm{d}\bm{v}.\label{eq:directional-information}
\end{equation}
The factor $16$ comes from $(e_{k}\times z_{ij})\cdot D_{ij}=2\mathcal{R}_{ij,k}$.
For general densities, we use the lower semicontinuous extension in \cite[Section 2.2]{Du}.
For $0<s\le h$, the spherical heat semigroup smooths $P^{ij}_{s}F_{t}$ along the angular fiber, so we can compute the information using \eqref{eq:directional-information}.
Fibers of zero mass contribute zero.
\begin{lemma}
\label{lem:particle-information}
Let $F_{t}$ be the evolution from the above bounded-energy initial density $F_{0}$, and suppose that
\begin{equation}
\frac{I(F_{0})}{N}\le M,\qquad\int M_{4}F_{0}\,\mathrm{d}\bm{v}\le M.\label{eq:bounded-initial-information}
\end{equation}
Write
\begin{equation}
\overline{K}(t)=\frac{1}{h}\int^{h}_{0}K_{12,\gamma}(P^{12}_{s}F_{t})\,\mathrm{d}s.\label{eq:averaged-directional-information}
\end{equation}
Then for $0\le t\le T$,
\begin{equation}
I(F_{t})\le I(F_{0}),\qquad\int^{T}_{0}\overline{K}(t)\,\mathrm{d}t\le C_{\gamma}\frac{I(F_{0})}{N}.\label{eq:fisher-estimates}
\end{equation}
The average fourth moment satisfies
\[
\int M_{4}F_{t}\,\mathrm{d}\bm{v}\le\int M_{4}F_{0}\,\mathrm{d}\bm{v}+C_{K,M}t.
\]
\end{lemma}
This lemma is proved in Subsection~\ref{sec:particle-estimates}.

Now take $F=F_{t}$ in Lemma \ref{lem:weighted-hardy}.
Lemma \ref{lem:particle-information} controls both $I(F_{t})/N$ and the expectation of \eqref{eq:fourth-moment-definition}.
For initial densities satisfying \eqref{eq:bounded-initial-information}, we get
\[
\frac{1}{N(N-1)}\sum_{i<j}\int F_{t}m_{ij}r^{2\gamma+4}_{ij}U^{2}_{ij}\,\mathrm{d}\bm{v}\le C\bigg(1+\frac{I(F_{t})}{N}+\int M_{4}F_{t}\,\mathrm{d}\bm{v}\bigg)\le C.
\]
Thus, for continuous functions $B_{ij}$ on the angular fibers satisfying $|B_{ij}|\le Cm_{ij}r^{\gamma+2}_{ij}U_{ij}$, we have
\[
\frac{Ch}{N(N-1)}\sum_{i<j}\int F_{t}\|B_{ij}\|^{2}_{L^{\infty}(\mathbb{S}^{2})}\,\mathrm{d}\bm{v}\le\frac{Ch}{N(N-1)}\sum_{i<j}\int F_{t}m_{ij}r^{2\gamma+4}_{ij}U^{2}_{ij}\,\mathrm{d}\bm{v}\le Ch.
\]
Applying Lemma \ref{lem:endpoint-absorption} to such $B_{ij}$ and using the estimate in \eqref{eq:endpoint-entropy} gives
\begin{equation}
\Theta_{1}+\frac{2}{hN(N-1)}\sum_{i<j}\int^{h}_{0}\int\big(P^{ij}_{s}F_{t}-F_{t}\big)B_{ij}\,\mathrm{d}\bm{v}\,\mathrm{d}s\le\frac{1}{2}\Theta_{1}+Ch.\label{eq:retained-drift-absorption}
\end{equation}
Take $B_{ij}=m_{ij}\Phi_{ij}$, which satisfies the above condition by \eqref{eq:drift-square-bound}.
The contribution of the retained pairs to $\Theta_{3}$ is therefore at most $-\Theta_{1}/2+Ch$.

\medskip
It remains to estimate the nearby pairs in crowded high-speed bands, for which $m_{ij}=0$.
We apply the last bound of Lemma~\ref{lem:angular-bounds} to the sum of the within-collision drift and the negative dissipation.
The next lemma controls the pair average of that bound using the occupancy numbers in \eqref{eq:speed-band-occupancy}.
\begin{lemma}
\label{lem:occupancy}
Take $\ell_{0}$ sufficiently large, depending only on the constants in the Gaussian upper bound for $f_t$ on $[0,T]$.
Then for any probability density $F$ supported on $E_{N}\le KN$, the occupancy numbers of the crowded velocity bands satisfy
\begin{equation}
\frac{1}{N}\int F\sum_{\ell\ge\ell_{0}}2^{\ell}k_{\ell}\mathbf{1}_{\mathcal{C}_{\ell}}\,\mathrm{d}\bm{v}\le C\big[H_{N}(F\,|\,G_{t})+N^{-1}\big].\label{eq:occupancy}
\end{equation}
In particular,
\[
\frac{1}{N^{2}}\sum_{i<j}\int F(1-m_{ij})r^{\gamma+3}_{ij}\min\bigg(r_{ij}U^{2}_{ij},\frac{U_{ij}}{r_{ij}}\bigg)\,\mathrm{d}\bm{v}\le C\big[H_{N}(F\,|\,G_{t})+N^{-1}\big].
\]
\end{lemma}

\begin{proof}
Under the reference product law $G_{t}$, the one-particle Gaussian upper bound gives
\[
k_{\ell}\sim\operatorname{Bin}(N,\pi_{\ell}(t)),\qquad \pi_{\ell}(t)=\int_{B_{\ell}}f_{t}(v)\,\mathrm{d}v\le Ce^{-c2^{2\ell}}.
\]
Take $\varepsilon_0>0$ sufficiently small and then increase $\ell_{0}$ so that $\pi_{\ell}(t)\exp(2\varepsilon_0\,2^{2\ell})\le\varepsilon_0 2^{-2\ell}$.
On $\mathcal{C}_{\ell}$ we have $2^{2\ell}k_{\ell}>N/2^{2\ell}$, so
\[
\mathbb{E}_{G_{t}}\big[\exp(\varepsilon_0\,2^{2\ell}k_{\ell})\mathbf{1}_{\mathcal{C}_{\ell}}\big]
\le\exp\bigg(-\frac{\varepsilon_0 N}{2^{2\ell}}\bigg)\big[1+\pi_{\ell}(t)(\exp(2\varepsilon_0\,2^{2\ell})-1)\big]^{N}
\le 1.
\]
Since $\sum_{\ell\ge\ell_{0}}2^{-\ell}\le1$, we can use $2^{-\ell}$ as weights in Jensen's inequality and assign the remaining weight to zero.
This yields
\[
\mathbb{E}_{G_{t}}\exp\bigg(\varepsilon_0\sum_{\ell\ge\ell_{0}}2^{\ell}k_{\ell}\mathbf{1}_{\mathcal{C}_{\ell}}\bigg)
\le 1+\sum_{\ell\ge\ell_{0}}2^{-\ell}\mathbb{E}_{G_{t}}\big[(\exp(\varepsilon_0\,2^{2\ell}k_{\ell})-1)\mathbf{1}_{\mathcal{C}_{\ell}}\big]
\le 2.
\]
Here we apply Jensen's inequality first to finitely many velocity bands and then take the limit by the monotone convergence theorem.

\smallskip

We now use the variational inequality for relative entropy to transfer the exponential moment bound from the reference product law to the particle law.
For every probability density $F$ and measurable function $X$, whenever the right-hand side is finite,
\begin{equation}
\int FX\,\mathrm{d}\bm{v}\le H_{N}(F\,|\,G_{t})+\frac{1}{N}\log\int e^{NX}G_{t}\,\mathrm{d}\bm{v}.\label{eq:entropy-variational}
\end{equation}
Taking $X=\frac{\varepsilon_0}{N}\sum_{\ell\ge\ell_{0}}2^{\ell}k_{\ell}\mathbf{1}_{\mathcal{C}_{\ell}}$ in \eqref{eq:entropy-variational} and using the exponential moment bound just obtained gives \eqref{eq:occupancy}.

\smallskip

For the discarded pairs in the $\ell$-th band, we use $r_{ij}<r_{0}\le1$, $\gamma+3\ge0$, and the bound of the minimum by the geometric mean to get
\[
\min\big(r^{\gamma+4}_{ij}U^{2}_{ij},r^{\gamma+2}_{ij}U_{ij}\big)=r^{\gamma+3}_{ij}\min\bigg(r_{ij}U^{2}_{ij},\frac{U_{ij}}{r_{ij}}\bigg)\le U^{3/2}_{ij}\le8\cdot2^{3\ell}.
\]
There are at most $k^{2}_{\ell}$ particle pairs in this band, and each particle in $B_{\ell}$ contributes at least $2^{2\ell-4}$ to $E_N$.
Therefore
\[
2^{2\ell}k_{\ell}\le16E_{N}\le16KN,\qquad\frac{2^{3\ell}k^{2}_{\ell}}{N^{2}}\le16K\frac{2^{\ell}k_{\ell}}{N}.
\]
Summing over the velocity bands for which $\mathcal{C}_{\ell}$ occurs and using \eqref{eq:occupancy} gives the second estimate.
\end{proof}
Now take $F=F_{t}$.
Lemma \ref{lem:angular-bounds} controls the drift plus negative dissipation on each angular fiber by the smaller of the two velocity weights above.
By Lemma \ref{lem:pair-cutoff-invariance}, we can take $1-m_{ij}$ outside the fiber integral.
Summing over the discarded pairs and applying the second estimate of Lemma \ref{lem:occupancy}, we obtain
\begin{equation}
\frac{1}{hN(N-1)}\sum_{i<j}\int^{h}_{0}\int(1-m_{ij})\big[P^{ij}_{s}F_{t}\Phi_{ij}-\mathcal{I}_{ij}(P^{ij}_{s}F_{t})\big]\,\mathrm{d}\bm{v}\,\mathrm{d}s\le C\big(H(t)+N^{-1}\big).\label{eq:discarded-pair-error}
\end{equation}
Using \eqref{eq:discarded-pair-error} for the discarded pairs and adding \eqref{eq:retained-drift-absorption} for the retained pairs gives
\begin{equation}
\begin{aligned}\Theta_{3}\le{} & -\frac{1}{2}\Theta_{1}+\frac{2}{hN(N-1)}\sum_{i<j}\int^{h}_{0}\int(1-m_{ij})\mathcal{I}_{ij}(P^{ij}_{s}F_{t})\,\mathrm{d}\bm{v}\,\mathrm{d}s\\
 & -\frac{2}{N(N-1)}\sum_{i<j}\int(1-m_{ij})F_{t}\Phi_{ij}\,\mathrm{d}\bm{v}+C\big(H(t)+N^{-1}+h\big).
\end{aligned}
\label{eq:drift-absorption-summary}
\end{equation}
The right-hand side retains the within-collision average dissipation and the pre-collision drift for the discarded pairs.
When we combine the four terms, the first cancels with the corresponding negative dissipation in $\Theta_{2}$, and the second cancels with the corresponding drift in $\Theta_{4}$.

\subsection{Estimating the empirical flux term}\label{sec:dissipation-absorption}

The term $\Theta_{4}$ in \eqref{eq:four-entropy-terms} is the pairing of the pre-collision relative logarithmic gradient with the empirical flux discrepancy.
We split the flux kernel into retained and discarded parts using the selection indicator $m_{ij}$ from \eqref{eq:pair-selection} and its complement $1-m_{ij}$.
We denote the flux discrepancy for the retained pairs and the relative logarithmic gradient by
\begin{equation}
\Xi_{i}=\frac{1}{N-1}\sum_{j\ne i}m_{ij}\mathcal{J}_{t}(v_{i},v_{j})-J_{t}(v_{i}),\qquad p_{i}=\begin{cases}
2\dfrac{\nabla_{v_{i}}\sqrt{F_{t}}}{\sqrt{F_{t}}}-\nabla_{v_{i}}\log G_{t}, & F_{t}>0,\\
0, & F_{t}=0.
\end{cases}\label{eq:empirical-defect}
\end{equation}
For the discarded pairs, the antisymmetry of the flux kernel lets us combine the sum into a sum over unordered pairs.
The pairwise integration by parts in the proof of Lemma~\ref{lem:collision-entropy} gives
\[
-\frac{1}{4}\int(1-m_{ij})F_{t}(p_{i}-p_{j})\cdot\mathcal{J}_{t}(v_{i},v_{j})\,\mathrm{d}\bm{v}=\int(1-m_{ij})F_{t}\Phi_{ij}\,\mathrm{d}\bm{v}.
\]
Here the selection indicator $m_{ij}$ is constant along the angular fiber, and the flux kernel is tangent to it.
Multiplying by $\frac{2}{N(N-1)}$ and summing, we get
\begin{equation}
\Theta_{4}=\frac{2}{N(N-1)}\sum_{i<j}\int(1-m_{ij})F_{t}\Phi_{ij}\,\mathrm{d}\bm{v}-\frac{1}{2N}\sum_{i}\int F_{t}p_{i}\cdot\Xi_{i}\,\mathrm{d}\bm{v}.\label{eq:flux-retained-split}
\end{equation}
The first term cancels the pre-collision drift in \eqref{eq:drift-absorption-summary}, so only the second term needs to be estimated.

\smallskip

The difficulty with the second term is that angular dissipation controls only the component of $p_i-p_j$ perpendicular to $v_i-v_j$.
We use the weighted empirical covariance to select configurations in which the velocities are sufficiently spread out in every direction.
Define
\begin{equation}
\begin{gathered}
\omega(v) =\langle v\rangle^{\gamma},
\quad \omega_{i}=\omega(v_{i}),
\quad \bar{\omega} =\frac{1}{N}\sum_{i}\omega_{i},
\quad\bar{v}_{\omega}=\frac{\sum_{i}\omega_{i}v_{i}}{\sum_{i}\omega_{i}},\\
Q =\frac{1}{N}\sum_{i}\omega_{i}(v_{i}-\bar{v}_{\omega})\otimes(v_{i}-\bar{v}_{\omega}).
\end{gathered}
\label{eq:weighted-covariance}
\end{equation}

\begin{lemma}
\label{lem:coercivity}
There are constants $c,C>0$ and $r_0\in(0,1]$, depending only on $T,\gamma,c_0,C_0$, such that the following hold for every $N\ge2$ and $t\in[0,T]$.
\smallskip

\textbf{(1) Cutoff for nondegenerate configurations.}
There exists a smooth function $\chi_t$ whose first derivatives with respect to all its arguments are uniformly bounded.
Define
\begin{equation}
\vartheta(\bm{v})=\chi_{t}\bigg(\frac{1}{N}\sum_{i}\omega_{i},\frac{1}{N}\sum_{i}\omega_{i}v_{i},\frac{1}{N}\sum_{i}\omega_{i}v_{i}\otimes v_{i}\bigg),\qquad0\le \vartheta\le1.\label{eq:configuration-cutoff}
\end{equation}
We suppress the dependence of $\vartheta$ on $t$.
The weighted mass and covariance in \eqref{eq:weighted-covariance} satisfy $\bar\omega\ge c$ and $Q\ge cI_3$ on the support of $\vartheta$.
The gradient bound below holds for every configuration and every $i$, and the last probability bound holds for every probability density $F$.
\begin{equation}
|\nabla_{v_{i}}\vartheta|\le\frac{C}{N},\qquad G_{t}(\vartheta<1)\le Ce^{-cN},\qquad F(\vartheta<1)\le C\big[H_{N}(F\,|\,G_{t})+N^{-1}\big].\label{eq:cutoff-properties}
\end{equation}
Here $G_t(\vartheta<1)$ and $F(\vartheta<1)$ denote the probabilities of the event $\{\bm v:\vartheta(\bm v)<1\}$ under the respective densities.

\smallskip

\textbf{(2) Dissipation lower bound.}
Fix a configuration $\bm v$ in the support of $\vartheta$ and take any family $(p_i)_{i=1}^{N}$ with $p_i\in\mathbb R^3$.
Let $(p_i^\perp)$ be the orthogonal projection of $(p_i)$ onto the complement of the common translations and dilations in the weighted inner product, so that
\begin{equation}
\begin{aligned}p_{i}-p^{\perp}_{i} & =\alpha+\sigma v_{i}\quad(1\le i\le N),\qquad(\alpha,\sigma)\in\mathbb{R}^{3}\times\mathbb{R},\\
\sum_{i}\omega_{i}p^{\perp}_{i} & =0,\qquad\sum_{i}\omega_{i}v_{i}\cdot p^{\perp}_{i}=0.
\end{aligned}
\label{eq:gradient-projection}
\end{equation}
Then the following lower bound holds.
\begin{equation}
\frac{1}{N(N-1)}\sum_{i<j:\,r_{ij}\ge r_{0}}(p_{i}-p_{j})\cdot a(z_{ij})(p_{i}-p_{j})\ge\frac{c}{N}\sum_{i}\omega_{i}\big(|p^{\perp}_{i}|^{2}+|v_{i}\times p^{\perp}_{i}|^{2}\big).\label{eq:coercivity}
\end{equation}
\end{lemma}

The proof is given in Subsection~\ref{sec:flux}.
\medskip

\textbf{Splitting the flux pairing by configuration.}
We split the second term in \eqref{eq:flux-retained-split} using the weights $1-\vartheta$ and $\vartheta$.
The part weighted by $1-\vartheta$ contributes only on $\{\vartheta<1\}$.
After integration by parts, we keep the pairwise drift term for Subsection~\ref{sec:combine-estimates}, where it is combined with the collision-time terms.
We control the other two terms using \eqref{eq:cutoff-properties}, which bounds the probability of $\{\vartheta<1\}$ under $F_t$ by $C(H(t)+N^{-1})$ and the gradient of $\vartheta$ by $C/N$.

The part weighted by $\vartheta$ includes all configurations with $\vartheta=1$ and the transition region $0<\vartheta<1$.
On its support, the weighted empirical covariance satisfies $Q\ge cI_3$.
By \eqref{eq:coercivity}, the pre-collision dissipation from pairs with $r_{ij}\ge r_0$ controls the projected relative logarithmic gradient $p_i^\perp$.
Young's inequality bounds its pairing with the empirical flux discrepancy by a fraction of this dissipation and a weighted mean square of the flux discrepancy, which we estimate by concentration.
For the common translation and dilation components, we integrate by parts and use concentration of the corresponding one-particle averages.

We denote the pre-collision dissipation weighted by $\vartheta$ by
\begin{equation}
\mathcal{D}_{r_{0},\vartheta}(F_{t}\,|\,G_{t}):=\frac{4}{N(N-1)}\sum_{i<j}\int \vartheta\,\mathbf{1}_{\{r_{ij}\ge r_{0}\}}\mathcal{I}_{ij}(F_{t})\,\mathrm{d}\bm{v}.\label{eq:dissipation-and-defect}
\end{equation}
The flux discrepancy in \eqref{eq:empirical-defect} includes all retained pairs, including the nearby pairs.

\smallskip
\textbf{Part weighted by $1-\vartheta$.}
Using $4\Phi_{ij}=G_t^{-1}D_{ij}\cdot(G_t\mathcal J_t(v_i,v_j))$ and the equation for the reference solution, integration by parts gives
\begin{equation}
\begin{aligned}-\frac{1}{2N}\sum_{i}\int(1-\vartheta)F_{t}p_{i}\cdot\Xi_{i}\,\mathrm{d}\bm{v} & =\frac{2}{N(N-1)}\sum_{i<j}\int m_{ij}(1-\vartheta)F_{t}\Phi_{ij}\,\mathrm{d}\bm{v}\\
 & \quad-\frac{1}{N}\sum_{i}\int(1-\vartheta)F_{t}\,\partial_{t}\log f_{t}(v_{i})\,\mathrm{d}\bm{v}\\
 & \quad-\frac{1}{2N}\sum_{i}\int F_{t}\,\nabla_{v_{i}}\vartheta\cdot\Xi_{i}\,\mathrm{d}\bm{v}.
\end{aligned}
\label{eq:flux-by-parts}
\end{equation}
To bound the last two terms, we use the following estimates for the reference solution.

\begin{lemma}
\label{lem:reference-flux}
The flux kernel $\mathcal J_t$ and the flux $J_t$ in \eqref{eq:reference-flux} satisfy the following estimates, where $r=|v-w|>0$.
\begin{align}
|\mathcal{J}_{t}(v,w)| & \le Cr^{\gamma+2}\min\{\langle v\rangle+\langle w\rangle,\ r(\langle v\rangle^{2}+\langle w\rangle^{2})\},\label{eq:flux-kernel}\\
|\nabla_{v}\mathcal{J}_{t}(v,w)| & \le Cr^{\gamma+2}(\langle v\rangle^{2}+\langle w\rangle^{2}),\label{eq:flux-kernel-derivative}\\
|J_{t}(v)|+|v\cdot J_{t}(v)| & \le C\langle v\rangle^{\gamma+3},\label{eq:macroscopic-flux}\\
|\nabla J_{t}(v)|+|\nabla(v\cdot J_{t}(v))|+|\partial_{t}\log f_{t}(v)| & \le C\langle v\rangle^{\gamma+4}.\label{eq:macroscopic-flux-derivatives}
\end{align}
\end{lemma}

Lemma~\ref{lem:reference-flux} is proved in Subsection~\ref{sec:reference-solution-proof}.

For $r_{ij}\le1$ and $r_{ij}\ge1$, we use the second and first entries of the minimum in \eqref{eq:flux-kernel}, respectively, and obtain $|\mathcal J_t(v_i,v_j)|\le CU_{ij}$.
On $E_N\le KN$, \eqref{eq:empirical-defect}, \eqref{eq:macroscopic-flux}, and \eqref{eq:macroscopic-flux-derivatives} give
\[
\begin{aligned}\frac{1}{N}\sum_{i}|\Xi_{i}| & \le\frac{C}{N(N-1)}\sum_{i\ne j}U_{ij}+\frac{C}{N}\sum_{i}\langle v_{i}\rangle^{\gamma+3}\le C_{K},\\
\frac{1}{N}\sum_{i}|\partial_{t}\log f_{t}(v_{i})| & \le\frac{C}{N}\sum_{i}\langle v_{i}\rangle^{\gamma+4}\le C_{K}.
\end{aligned}
\]
Together with the cutoff bounds of Lemma~\ref{lem:coercivity}, these estimates give the following bounds for the last two terms on the right-hand side of \eqref{eq:flux-by-parts}.
\[
\begin{aligned}\bigg|\frac{1}{N}\sum_{i}\int(1-\vartheta)F_{t}\,\partial_{t}\log f_{t}(v_{i})\,\mathrm{d}\bm{v}\bigg| & \le C_{K}F_{t}(\vartheta<1)\le C\big(H(t)+N^{-1}\big),\\
\bigg|\frac{1}{2N}\sum_{i}\int F_{t}\nabla_{v_{i}}\vartheta\cdot\Xi_{i}\,\mathrm{d}\bm{v}\bigg| & \le\frac{C}{N}\int F_{t}\frac{1}{N}\sum_{i}|\Xi_{i}|\,\mathrm{d}\bm{v}\le\frac{C_{K}}{N}.
\end{aligned}
\]
For the pairwise integration by parts, insert a smooth cutoff in $r_{ij}$ near zero.
The derivative of this cutoff makes no contribution because the flux kernel is tangent to the angular fibers.
The cutoff can then be removed using the weak derivative $\nabla F_t$ in $L^1$ and the flux and drift bounds on the bounded energy support, where $F_t$ is bounded.
The selection indicator $m_{ij}$ is constant along the angular fiber.

\smallskip
\textbf{Part weighted by $\vartheta$.} Take $p_i^\perp$ as in \eqref{eq:gradient-projection}.
The formula for the spherical gradient, $\nabla_{e_{ij}}=\frac{r_{ij}}{2}(I-e_{ij}\otimes e_{ij})D_{ij}$, and \eqref{eq:relative-dissipation-and-drift} give
\[
4\mathcal{I}_{ij}(F_{t})=F_{t}(p_{i}-p_{j})\cdot a(z_{ij})(p_{i}-p_{j}).
\]
Multiplying the dissipation lower bound in Lemma~\ref{lem:coercivity} by $\vartheta F_t$ and integrating, we obtain
\[
\mathcal{D}_{r_{0},\vartheta}(F_{t}\,|\,G_{t})\ge\frac{c}{N}\sum_{i}\int \vartheta F_{t}\omega_{i}\big(|p^{\perp}_{i}|^{2}+|v_{i}\times p^{\perp}_{i}|^{2}\big)\,\mathrm{d}\bm{v}.
\]
The inverse matrix of the quadratic form on the right-hand side is
\[
\big[\omega_{i}\big(\langle v_{i}\rangle^{2}I-v_{i}\otimes v_{i}\big)\big]^{-1}=\langle v_{i}\rangle^{-\gamma-2}(I+v_{i}\otimes v_{i}).
\]
Thus, for any $\eta>0$, Young's inequality gives
\begin{equation}
\begin{aligned}-\frac{1}{N}\sum_{i}\int \vartheta F_{t}\,p^{\perp}_{i}\cdot\Xi_{i}\,\mathrm{d}\bm{v} & \le\eta\,\mathcal{D}_{r_{0},\vartheta}(F_{t}\,|\,G_{t})\\
 & \quad+\frac{C_{\eta}}{N}\sum_{i}\int F_{t}\langle v_{i}\rangle^{-\gamma-2}\big(|\Xi_{i}|^{2}+|v_{i}\cdot\Xi_{i}|^{2}\big)\,\mathrm{d}\bm{v}.
\end{aligned}
\label{eq:dual-weight}
\end{equation}
For the second term on the right-hand side, it remains to estimate the mean square of the empirical flux discrepancy with this velocity weight.

\begin{lemma}
\label{lem:flux-concentration}
Let $\Xi_i$ be as in \eqref{eq:empirical-defect}, with the selection indicator $m_{ij}$ given by \eqref{eq:pair-selection}.
For any probability density $F$ supported on $E_N\le KN$, we have
\[
\frac{1}{N}\sum_{i}\int F\langle v_{i}\rangle^{-\gamma-2}\big(|\Xi_{i}|^{2}+|v_{i}\cdot\Xi_{i}|^{2}\big)\,\mathrm{d}\bm{v}\le C\big[H_{N}(F\,|\,G_{t})+N^{-1}\big].
\]
The constant $C$ is independent of $N$ and $h$.
\end{lemma}

The proof is given in Subsection~\ref{sec:concentration}.
Taking $F=F_t$, the lemma bounds the quadratic remainder in \eqref{eq:dual-weight} by $C_\eta(H(t)+N^{-1})$.

\smallskip

It remains to estimate the pairing in the common translation and dilation directions, $\sum_i(p_i-p_i^\perp)\cdot\Xi_i$.
Projecting $(\Xi_i/\omega_i)_i$ onto these directions in the weighted inner product of Lemma~\ref{lem:coercivity} gives
\begin{equation}
\Xi_{i}=\Xi^{\perp}_{i}+\omega_{i}(\lambda+\mu v_{i}),\qquad\sum_{i}\Xi^{\perp}_{i}=0,\qquad\sum_{i}v_{i}\cdot\Xi^{\perp}_{i}=0.\label{eq:flux-projection}
\end{equation}
By \eqref{eq:flux-projection} and the orthogonality of $p_i^\perp$,
\[
\sum_{i}p_{i}\cdot\Xi_{i}=\sum_{i}p^{\perp}_{i}\cdot\Xi_{i}+\sum_{i}\omega_{i}p_{i}\cdot(\lambda+\mu v_{i}).
\]
To estimate the second term, we sum over unordered pairs in \eqref{eq:empirical-defect}.
The antisymmetry and tangency of the flux kernel give, respectively,
\begin{equation}
\sum_{i}\Xi_{i}=-\sum_{i}J_{t}(v_{i}),\qquad\sum_{i}v_{i}\cdot\Xi_{i}=-\sum_{i}v_{i}\cdot J_{t}(v_{i}).\label{eq:flux-cancellation}
\end{equation}
Thus $\lambda$ and $\mu$ in \eqref{eq:flux-projection} are determined by two empirical averages of the reference flux.
The next lemma controls the remaining pairing by integration by parts and concentration bounds for these empirical averages.

\begin{lemma}
\label{lem:translation-dilation-flux}
For the quantities defined in \eqref{eq:empirical-defect} and \eqref{eq:flux-projection}, we have
\begin{equation}
\bigg|\frac{1}{N}\sum_{i}\int \vartheta F_{t}\omega_{i}p_{i}\cdot(\lambda+\mu v_{i})\,\mathrm{d}\bm{v}\bigg|\le C\big(H(t)+N^{-1}\big).\label{eq:translation-dilation-flux}
\end{equation}
\end{lemma}

Lemma~\ref{lem:translation-dilation-flux} is proved in Subsection~\ref{sec:flux}.

Take $\eta=\frac12$ in \eqref{eq:dual-weight}.
Combining the estimate for the projected part with Lemma~\ref{lem:translation-dilation-flux} and including the factor $\frac12$ in the flux pairing, we get
\[
-\frac{1}{2N}\sum_{i}\int \vartheta F_{t}p_{i}\cdot\Xi_{i}\,\mathrm{d}\bm{v}\le\frac{1}{4}\mathcal{D}_{r_{0},\vartheta}(F_{t}\,|\,G_{t})+C\big(H(t)+N^{-1}\big).
\]
Substituting this bound and \eqref{eq:flux-by-parts} into \eqref{eq:flux-retained-split} gives the conclusion of this subsection.
\begin{equation}
\begin{aligned}\Theta_{4}\le{} & \frac{1}{4}\mathcal{D}_{r_{0},\vartheta}(F_{t}\,|\,G_{t})+\frac{2}{N(N-1)}\sum_{i<j}\int(1-m_{ij})F_{t}\Phi_{ij}\,\mathrm{d}\bm{v}\\
 & +\frac{2}{N(N-1)}\sum_{i<j}\int m_{ij}(1-\vartheta)F_{t}\Phi_{ij}\,\mathrm{d}\bm{v}+C\big(H(t)+N^{-1}\big).
\end{aligned}
\label{eq:flux-step-summary}
\end{equation}

\subsection{The relative entropy estimate under the energy bound}\label{sec:combine-estimates}

Substitute \eqref{eq:drift-absorption-summary} and \eqref{eq:flux-step-summary} into \eqref{eq:four-entropy-terms}.
The terms involving $(1-m_{ij})F_t\Phi_{ij}$ in the two upper bounds have opposite signs and cancel.
The within-collision average dissipation weighted by $1-m_{ij}$ in \eqref{eq:drift-absorption-summary} also cancels the corresponding part of $\Theta_2$, so we obtain
\begin{equation}
\begin{aligned}H'(t)\le{} & \frac{1}{2}\Theta_{1}+\frac{1}{4}\mathcal{D}_{r_{0},\vartheta}(F_{t}\,|\,G_{t})\\
 & -\frac{2}{hN(N-1)}\sum_{i<j}\int^{h}_{0}\int m_{ij}\mathcal{I}_{ij}(P^{ij}_{s}F_{t})\,\mathrm{d}\bm{v}\,\mathrm{d}s\\
 & +\frac{2}{N(N-1)}\sum_{i<j}\int m_{ij}(1-\vartheta)F_{t}\Phi_{ij}\,\mathrm{d}\bm{v}+C\big(H(t)+N^{-1}+h\big).
\end{aligned}
\label{eq:remaining-entropy-target}
\end{equation}
Recall from \eqref{eq:relative-dissipation-and-drift} that $\mathcal{I}_{ij}(q)=r_{ij}^{\gamma}q|\nabla_{e_{ij}}\log(q/G_t)|^{2}$ and $\Phi_{ij}=A_{ij}G_t/G_t$.
The positive dissipation in the first line is evaluated before the collision, while the negative dissipation in the second line is averaged over the collision time.
To estimate their difference, we first replace the cutoff $\vartheta$ by a weight that is constant along the angular fiber.

For the pair $\{i,j\}$, fix $u_{ij},r_{ij}$ and the velocities of the other particles, and set
\begin{equation}
\vartheta_{ij}=\max_{e_{ij}\in\mathbb{S}^{2}}\vartheta(\bm{v}),\qquad\beta_{ij}=\vartheta_{ij}\mathbf{1}_{\{r_{ij}\ge r_{0}\}}.\label{eq:fiber-cutoff-def}
\end{equation}
A single rotation moves only $v_i$ and $v_j$, and each velocity moves by at most $r_{ij}$.
Each of the three empirical moments in \eqref{eq:configuration-cutoff} is an average of bounded Lipschitz functions, so it changes by at most $\frac{C}{N}\min(r_{ij},1)$.
The derivative bound on $\chi_t$ gives
\begin{equation}
0\le \vartheta_{ij}-\vartheta\le\frac{C}{N}\min(r_{ij},1).\label{eq:fiber-cutoff}
\end{equation}
By \eqref{eq:fiber-cutoff} and Lemma~\ref{lem:angular-bounds},
\[
\begin{gathered}
|(\vartheta_{ij}-\vartheta)\Phi_{ij}|\le\frac{C}{N}\min(r_{ij},1)r^{\gamma+2}_{ij}U_{ij}\le\frac{C}{N}U_{ij},\\
\frac{1}{N(N-1)}\sum_{i<j}U_{ij}=\frac{E_{N}}{N}-\frac{1}{2}\le K.
\end{gathered}
\]
It follows that replacing $1-\vartheta$ by $1-\vartheta_{ij}$ in the drift in \eqref{eq:remaining-entropy-target} costs at most $C_K/N$.

\smallskip

The selection indicator $m_{ij}=1$ for $r_{ij}\ge r_0$, which gives the decomposition
\[
m_{ij}=\beta_{ij}+m_{ij}\vartheta_{ij}\mathbf{1}_{\{r_{ij}<r_{0}\}}+m_{ij}(1-\vartheta_{ij}).
\]
The middle term multiplies a nonpositive within-collision dissipation term and can be dropped.
For the first term we add and subtract the pre-collision dissipation.
We then write the pre-collision drift weighted by $1-\vartheta_{ij}$ as the within-collision drift plus a correction due to the difference of the densities.
This gives
\begin{equation}
\begin{aligned} -m_{ij}\mathcal{I}_{ij}(P^{ij}_{s}F_{t}) & + m_{ij}(1-\vartheta_{ij})F_{t}\Phi_{ij}
 \le-\beta_{ij}\mathcal{I}_{ij}(F_{t})\\
 & +\beta_{ij}\big[\mathcal{I}_{ij}(F_{t})-\mathcal{I}_{ij}(P^{ij}_{s}F_{t})\big] +m_{ij}(1-\vartheta_{ij})(F_{t}-P^{ij}_{s}F_{t})\Phi_{ij}\\
 & +m_{ij}(1-\vartheta_{ij})\big[P^{ij}_{s}F_{t}\Phi_{ij}-\mathcal{I}_{ij}(P^{ij}_{s}F_{t})\big].
\end{aligned}
\label{eq:split-combined-residuals}
\end{equation}
We estimate the right-hand side of \eqref{eq:split-combined-residuals} in three steps.

\smallskip
\textbf{Step 1.} Use the first term on the right-hand side of \eqref{eq:split-combined-residuals} to absorb the pre-collision dissipation in \eqref{eq:remaining-entropy-target}.
By \eqref{eq:fiber-cutoff-def} and \eqref{eq:dissipation-and-defect}, $\beta_{ij}\ge \vartheta\mathbf 1_{\{r_{ij}\ge r_0\}}$, so
\[
\frac{1}{4}\mathcal{D}_{r_{0},\vartheta}(F_{t}\,|\,G_{t})-\frac{2}{N(N-1)}\sum_{i<j}\int\beta_{ij}\mathcal{I}_{ij}(F_{t})\,\mathrm{d}\bm{v}\le-\frac{1}{4}\mathcal{D}_{r_{0},\vartheta}(F_{t}\,|\,G_{t}).
\]
This absorbs the pre-collision dissipation used to estimate the flux in \eqref{eq:flux-step-summary}.

\smallskip
\textbf{Step 2.} Estimate the dissipation difference and the drift correction, the second and third terms on the right-hand side of \eqref{eq:split-combined-residuals}.
For a nonnegative density $q$ on the sphere, define its Fisher information by
\begin{equation}
I_{\mathbb{S}^{2}}(q)=4\int_{\mathbb{S}^{2}}|\nabla_{e}\sqrt{q}|^{2}\,\mathrm{d}e.\label{eq:angular-fisher-definition}
\end{equation}
On almost every angular fiber of positive mass with $r_{ij}>0$, expand the square in \eqref{eq:relative-dissipation-and-drift} and integrate the cross term by parts on the sphere.
Substitute $F_t$ and $P_s^{ij}F_t$, respectively, and subtract to obtain
\begin{equation}
\begin{aligned} & \int_{\mathbb{S}^{2}}\big[\mathcal{I}_{ij}(F_{t})-\mathcal{I}_{ij}(P^{ij}_{s}F_{t})\big]\,\mathrm{d}e_{ij}\\
 & \quad=r^{\gamma}_{ij}\big[I_{\mathbb{S}^{2}}(F_{t})-I_{\mathbb{S}^{2}}(P^{ij}_{s}F_{t})\big]+\int_{\mathbb{S}^{2}}(F_{t}-P^{ij}_{s}F_{t})(\Phi_{ij}+A_{ij}g_{ij})\,\mathrm{d}e_{ij}.
\end{aligned}
\label{eq:dissipation-difference}
\end{equation}
We control the first term on the right-hand side using the Fisher information estimate for the heat equation on the sphere.

\begin{lemma}
\label{lem:angular-fisher-derivative}
Let $u_\tau$ be a smooth positive solution of the heat equation $\partial_\tau u_\tau=\Delta_{\mathbb S^2}u_\tau$ on the unit sphere.
For $\tau>0$, we have
\begin{equation}
\bigg|\frac{\mathrm{d}}{\mathrm{d}\tau}I_{\mathbb{S}^{2}}(u_{\tau})\bigg|\le C\sum^{3}_{k=1}\int_{\mathbb{S}^{2}}\frac{|\mathcal{R}^{2}_{k}u_{\tau}|^{2}}{u_{\tau}}\,\mathrm{d}e,\qquad\mathcal{R}_{k}=(e_{k}\times e)\cdot\nabla_{e}.\label{eq:angular-fisher-derivative}
\end{equation}
\end{lemma}

The proof is given in Subsection~\ref{sec:heat-flow}.

Fix an angular fiber and take $\tau=sr_{ij}^\gamma$ in \eqref{eq:angular-fisher-derivative}.
The chain rule gives
\[
\bigg|\frac{\mathrm{d}}{\mathrm{d}s}\big[r^{\gamma}_{ij}I_{\mathbb{S}^{2}}(P^{ij}_{s}F_{t})\big]\bigg|\le Cr^{2\gamma}_{ij}\sum^{3}_{k=1}\int_{\mathbb{S}^{2}}\frac{|\mathcal{R}^{2}_{ij,k}P^{ij}_{s}F_{t}|^{2}}{P^{ij}_{s}F_{t}}\,\mathrm{d}e_{ij}.
\]
To compare with the weight in the second-order directional information \eqref{eq:directional-information}, note that
\[
\beta_{ij}r^{2\gamma}_{ij}=\beta_{ij}r^{\gamma+2}_{ij}r^{\gamma-2}_{ij}\le r^{\gamma+2}_{0}r^{\gamma-2}_{ij}.
\]
The last inequality uses $r_{ij}\ge r_0$ whenever $\beta_{ij}>0$.
For $\gamma<-2$, this is where we need to exclude small relative speeds.
Integrate the derivative of the Fisher information from $\varepsilon>0$ to $s$, multiply by $\beta_{ij}$, and integrate over the remaining fiber variables.
By $L^1$ continuity of the semigroup at the initial time and lower semicontinuity of the spherical Fisher information \eqref{eq:angular-fisher-definition}, letting $\varepsilon\downarrow0$ gives
\[
\int\beta_{ij}r^{\gamma}_{ij}\bigg(4|\nabla_{e_{ij}}\sqrt{F_{t}}|^{2}-4|\nabla_{e_{ij}}\sqrt{P^{ij}_{s}F_{t}}|^{2}\bigg)\,\mathrm{d}\bm{v}\le C_{r_{0}}\int^{s}_{0}K_{ij,\gamma}(P^{ij}_{u}F_{t})\,\mathrm{d}u.
\]
The integral at the initial time is finite because $r_{ij}^\gamma|\nabla_{e_{ij}}\sqrt{F_t}|^2\le\frac14r_0^{\gamma+2}|D_{ij}\sqrt{F_t}|^2$ on the pairs with $r_{ij}\ge r_0$.
Averaging over $s$ and using exchangeability and \eqref{eq:averaged-directional-information}, we have
\[
\frac{1}{h}\int^{h}_{0}\int^{s}_{0}K_{ij,\gamma}(P^{ij}_{u}F_{t})\,\mathrm{d}u\,\mathrm{d}s=\int^{h}_{0}\frac{h-u}{h}K_{ij,\gamma}(P^{ij}_{u}F_{t})\,\mathrm{d}u\le h\overline{K}(t).
\]
Thus the loss after averaging over the particle pairs is at most $Ch\overline K(t)$.

\smallskip

The second term on the right-hand side of \eqref{eq:dissipation-difference}, multiplied by $\beta_{ij}$, and the third term of \eqref{eq:split-combined-residuals} both contain $F_t-P_s^{ij}F_t$.
Since $\beta_{ij}$ is constant along the angular fiber, we combine them under the integral as $(P_s^{ij}F_t-F_t)B_{ij}$, where
\begin{equation}
B_{ij}=-\beta_{ij}(\Phi_{ij}+A_{ij}g_{ij})-m_{ij}(1-\vartheta_{ij})\Phi_{ij}.\label{eq:combined-linear-coefficient}
\end{equation}
By $0\le\beta_{ij}\le m_{ij}$ and Lemma~\ref{lem:angular-bounds}, the coefficient in \eqref{eq:combined-linear-coefficient} satisfies $|B_{ij}|\le Cm_{ij}r_{ij}^{\gamma+2}U_{ij}$.
We can therefore apply \eqref{eq:retained-drift-absorption} to the two contributions together and obtain
\[
\frac{1}{2}\Theta_{1}+\frac{2}{hN(N-1)}\sum_{i<j}\int^{h}_{0}\int(P^{ij}_{s}F_{t}-F_{t})B_{ij}\,\mathrm{d}\bm{v}\,\mathrm{d}s\le Ch.
\]
This uses up the endpoint relative entropy remaining in \eqref{eq:remaining-entropy-target}.

\smallskip
\textbf{Step 3.} Estimate the last term of \eqref{eq:split-combined-residuals} by treating the drift and the negative dissipation together at $P_s^{ij}F_t$.
Since $m_{ij}(1-\vartheta_{ij})$ is constant along the angular fiber, Lemma~\ref{lem:angular-bounds} controls its average over the collision time.
Averaging over the pairs gives the upper bound
\[
\frac{C}{N(N-1)}\sum_{i<j}\int F_{t}(1-\vartheta_{ij})\min\big(r^{\gamma+4}_{ij}U^{2}_{ij},r^{\gamma+2}_{ij}U_{ij}\big)\,\mathrm{d}\bm{v}.
\]
For $r_{ij}\le1$, the velocity weights of the two particles are comparable, and we use the first term in the minimum.
For $r_{ij}\ge1$, we have $r_{ij}^{\gamma+2}\le1$ and use the second term.
In both cases,
\[
\min\big(r^{\gamma+4}_{ij}U^{2}_{ij},r^{\gamma+2}_{ij}U_{ij}\big)\le C\langle v_{i}\rangle^{2}\langle v_{j}\rangle^{2}.
\]
Taking $1-\vartheta_{ij}\le\mathbf 1_{\{\vartheta<1\}}$ outside the sum and using the energy bound and Lemma~\ref{lem:coercivity}, we obtain
\[
\frac{C}{N(N-1)}\int_{\{\vartheta<1\}}F_{t}E^{2}_{N}\,\mathrm{d}\bm{v}\le C_{K}F_{t}(\vartheta<1)\le C\big(H(t)+N^{-1}\big).
\]

Substituting these estimates into \eqref{eq:remaining-entropy-target} and dropping the remaining negative dissipation gives
\begin{equation}
H'(t)\le C\big(H(t)+N^{-1}+h\big)+Ch\overline{K}(t)\qquad\text{for almost every }t\in(0,T).\label{eq:entropy-after-absorption}
\end{equation}
By Lemma~\ref{lem:particle-information}, $\int_0^T\overline K(t)\,\mathrm dt$ is uniformly bounded.
Applying Grönwall's inequality to \eqref{eq:entropy-after-absorption} gives the following estimate.
Here the initial density satisfies the conditions of Lemma~\ref{lem:collision-entropy}, and the initial Fisher information and fourth moment satisfy \eqref{eq:bounded-initial-information}.
\begin{equation}
\sup_{0\le t\le T}H_{N}(F_{t}\,|\,G_{t})\le C_{T,K,M}\bigg(H_{N}(F_{0}\,|\,G_{0})+\frac{1}{N}+h\bigg).\label{eq:bounded-energy-entropy}
\end{equation}
The constant in this estimate is independent of the two-sided comparison constants for the initial density.
In the next subsection we check that the truncated product initial density satisfies this two-sided comparison, and then apply the estimate.

\subsection{Removing the initial energy cutoff}\label{sec:main-proof}

We truncate the product initial density $G_0=f_0^{\otimes N}$ by the conserved energy, as in Feng--Wang~\cite[Definition 3.1]{FW2}.
Since the mean of $E_N/N$ under $G_0$ is $2$, we may fix $K=5$ throughout.
Choose a smooth function $0\le\chi_K\le1$ equal to $1$ on $[0,K-1]$ and to $0$ on $[K,\infty)$, and set
\[
\theta_N(\bm{v})=\chi_K^2\bigg(\frac{E_N(\bm{v})}{N}\bigg),\qquad \mathcal{Z}_N=\int\theta_NG_0\,\mathrm{d}\bm{v},\qquad F_0^K=\frac{\theta_NG_0}{\mathcal{Z}_N}.
\]
Markov's inequality gives $1-\mathcal{Z}_N\le G_0(E_N/N>4)\le\tfrac12$.
On the same tail, $E_N/N\le(E_N/N-2)^2$, so independence gives
\begin{equation}
\frac{1}{N}\int(1-\theta_N)E_NG_0\,\mathrm{d}\bm{v}
\le\int\bigg(\frac{E_N}{N}-2\bigg)^2G_0\,\mathrm{d}\bm{v}
=\frac{1}{N}\int_{\mathbb R^3}(|v|^2-1)^2f_0(v)\,\mathrm{d}v\le\frac{C}{N}.\label{eq:energy-tail}
\end{equation}

We now check the hypotheses of \eqref{eq:bounded-energy-entropy} for $F_0^K$.
It is exchangeable, and $G_0/\mathcal{Z}_N$ is continuous and strictly positive on the compact set $\{E_N\le KN\}$, so the two-sided comparison in Lemma~\ref{lem:collision-entropy} holds with $\rho=\theta_N$.
Since $F_0^K\le2G_0$, its mean fourth moment is bounded by $2\int_{\mathbb R^3}|v|^4f_0(v)\,\mathrm{d}v$.
For the Fisher information, \eqref{eq:initial-data} and the energy normalization give
\begin{equation}
I(f_0)=\int_{\mathbb R^3}|\nabla\log f_0|^2f_0\,\mathrm{d}v
\le C_0^2\int_{\mathbb R^3}\langle v\rangle^2f_0(v)\,\mathrm{d}v=2C_0^2.\label{eq:initial-fisher-bound}
\end{equation}
Applying the product rule to $\sqrt{F_0^K}=\mathcal{Z}_N^{-1/2}\chi_K(E_N/N)\sqrt{G_0}$ and using $\nabla_{v_i}E_N=2v_i$, we obtain
\[
I(F_0^K)\le\frac{2N}{\mathcal{Z}_N}I(f_0)
+\frac{32\|\chi_K'\|_\infty^2}{\mathcal{Z}_N N^2}\int\sum_{i=1}^N|v_i|^2G_0\,\mathrm{d}\bm{v}\le CN,
\]
where the last integral equals $N$.
Finally, $F_0^K/G_0\le1/\mathcal{Z}_N\le2$ gives $H_N(F_0^K\,|\,G_0)\le(\log 2)/N$.
Thus \eqref{eq:bounded-energy-entropy} applies to the evolution $F_t^K$ from $F_0^K$ and yields
\[
\sup_{0\le t\le T}H_N(F_t^K\,|\,G_t)\le C_T\bigg(\frac{1}{N}+h\bigg).
\]

It remains to recover the entropy of the full particle density $F_t^{N,h}$.
Every collision preserves $E_N$, so multiplication by $\theta_N$ commutes with the particle semigroup and $\mathcal{Z}_N F_t^K=\theta_NF_t^{N,h}$.
The part of the entropy weighted by $\theta_N$ therefore satisfies
\begin{equation}
\frac{1}{N}\int\theta_N F_t^{N,h}\log\frac{F_t^{N,h}}{G_t}\,\mathrm{d}\bm{v}
=\mathcal{Z}_N\big[H_N(F_t^K\,|\,G_t)-H_N(F_t^K\,|\,F_t^{N,h})\big]
\le \mathcal{Z}_N H_N(F_t^K\,|\,G_t).\label{eq:recover-product-entropy}
\end{equation}
For the remaining part, order preservation gives $F_t^{N,h}\le C_0^N$ from $G_0\le C_0^N$, and the Gaussian lower bound in Proposition~\ref{prop:reference-estimates} gives $\log(F_t^{N,h}/G_t)\le C_TE_N$.
Since $(1-\theta_N)E_N$ is conserved along each trajectory, \eqref{eq:energy-tail} yields
\[
\frac{1}{N}\int(1-\theta_N)F_t^{N,h}\log\frac{F_t^{N,h}}{G_t}\,\mathrm{d}\bm{v}
\le\frac{C_T}{N}\int(1-\theta_N)E_NG_0\,\mathrm{d}\bm{v}\le\frac{C_T}{N}.
\]
Adding this bound to \eqref{eq:recover-product-entropy} gives \eqref{eq:entropy-rate} and completes the proof of Theorem~\ref{thm:entropy-rate}.

\section{Auxiliary estimates}\label{sec:lemma-proofs}

\subsection{Estimates for the Landau solution and the collision flux}\label{sec:reference-solution-proof}
\begin{proof}[Proof of Proposition~\ref{prop:reference-estimates}]
When $\gamma=-3$, the Gaussian upper bound and the energy control the initial entropy, and \eqref{eq:initial-fisher-bound} controls the initial Fisher information.
The estimates of Feng--Wang~\cite[Proposition~1.6]{FW2} therefore give the conclusion directly.

The logarithmic gradient estimate below uses the same Bernstein quotient as in our earlier work on uniformly elliptic Landau-type equations~\cite[Theorem~4.1(ii)]{DL}.
For $\gamma\in(-3,-2]$, we write the Landau equation as
\[
\partial_{t}f=\bar a:\nabla^{2}f+\bar{c} f,\qquad \bar a=\tfrac{1}{2} a*f,\qquad \bar{c}=(\gamma+3)|\cdot|^{\gamma}*f.
\]

Since $B(0,\sqrt{2})$ contains at least half of the initial mass, it contains a point $v_*$ with $f_0(v_*)\ge (2|B(0,\sqrt{2})|)^{-1}$.
Integrating the bound on $\nabla\log f_0$ in \eqref{eq:initial-data} along the segment from $v_*$ to $v$ gives $\log f_0(v)\ge-C\langle v\rangle^2$.
We first work with smooth data that agree with a Maxwellian outside a ball.

As in Guillen--Silvestre~\cite[Section 11]{GS}, the Sobolev inequality and monotonicity of the Fisher information give $\|f_t\|_3\le CI(f_0)$.
Interpolating with the moment bounds of their Theorem 2.4 controls $\|\langle v\rangle^k f_t\|_2$ for every fixed $k$, so their Theorem 2.2 with $p=2$ gives $\|f_t\|_\infty\le C_T(1+t^{-3/4})$.
For any probability density $\rho$, splitting at $|v-w|=1$ gives
\[
\sup_v\int |v-w|^\gamma\rho(w)\,\mathrm{d}w
\le 1+\frac{4\pi}{\gamma+3}\|\rho\|_\infty.
\]
Thus $\|\bar{c}(t,\cdot)\|_\infty\le C_T(1+t^{-3/4})$ is integrable at zero, and the maximum principle gives
\[
\|f_t\|_\infty\le\|f_0\|_\infty
\exp\bigg(\int_0^t\|\bar{c}(s,\cdot)\|_\infty\,\mathrm{d}s\bigg)\le C_T.
\]
Theorem 2.3 of~\cite{GS} now propagates the Gaussian upper bound.
For the lower bound, $\bar a$ is bounded by~\cite[Lemma 3.3]{TabWS} and $\bar{c}\ge0$.
Thus $ce^{-Lt-C|v|^2}$ is a subsolution for $L\ge2C\sup_{t,v}\operatorname{tr}\bar a$, as in the proof of~\cite[Proposition 3.6]{TabWS}.
Comparison propagates the initial Gaussian lower bound.

\smallskip

\textbf{Coefficient estimates.}
By Tabary~\cite[Lemma 3.2]{TabWS}, the smallest eigenvalue $\lambda$ of $\bar a$ satisfies $\lambda\ge c\langle v\rangle^\gamma$.
For $j=0,1,2$, the kernel satisfies $|\nabla^j a(z)|\le C|z|^{\gamma+2-j}$ away from the origin.
These are also its distributional derivatives, since the boundary terms from integration by parts on $|z|>\varepsilon$ are $O(\varepsilon^{\gamma+3})$ and $\gamma>-3$.
Using $f_t(w)\le C_T\langle w\rangle^{-4}$ in the convolution estimate of Carrapatoso--Mischler~\cite[Lemma 4.1]{CM}, we obtain
\[
|\nabla^j\bar a(t,v)|\le C_T\langle v\rangle^{\gamma+2-j}\quad(j=0,1,2),\qquad
0\le \bar{c}(t,v)\le C_T\langle v\rangle^\gamma.
\]
When $j=0$ and $\gamma=-2$, the kernel $a$ is bounded and the mass bound suffices.
In particular, $|\nabla \bar a|^{2}/\lambda\le C\langle v\rangle^{\gamma+2}\le C$.
For the cubic term in the Bernstein estimate, we use the cancellation in Feng--Wang~\cite[proof of Lemma 2.2(2)]{FW2}.
Differentiation along $\xi$ leaves $\xi\times(v-w)$ unchanged, so
\[
\begin{aligned}
2\xi\cdot \bar a\,\xi
 &=\int |v-w|^\gamma|\xi\times(v-w)|^2 f(w)\,\mathrm{d}w,\\
2(\xi\cdot\nabla\bar a):(\xi\otimes\xi)
 &=\gamma\int |v-w|^{\gamma-2}[\xi\cdot(v-w)]|\xi\times(v-w)|^2 f(w)\,\mathrm{d}w.
\end{aligned}
\]
On $|v-w|\ge\langle v\rangle/2$, the absolute value of the second integrand is bounded by the first times $C|\xi|/\langle v\rangle$.
On the complement, $\langle w\rangle\ge\langle v\rangle/2$, so $f(w)\le C_T\langle v\rangle^{-5}$ by the Gaussian upper bound.
The contribution there is at most
\[
C_T|\xi|^3\langle v\rangle^{-5}\int_{|z|<\langle v\rangle/2}|z|^{\gamma+1}\,\mathrm{d}z
\le C_T|\xi|^3\langle v\rangle^{\gamma-1}.
\]
The lower bound on $\lambda$ therefore gives
\[
|(\xi\cdot\nabla\bar a):(\xi\otimes\xi)|\le C_T\frac{|\xi|(\xi\cdot\bar a\,\xi)}{\langle v\rangle}.
\]

\smallskip

To bound the derivatives of $\bar{c}$, split its kernel with a smooth cutoff at $|z|=1$.
Differentiating $f$ near the origin and the kernel away from it gives
\[
\|\nabla^j\bar{c}\|_\infty\le C(1+\|\nabla^j f\|_\infty)\qquad(j=1,2).
\]
It suffices to estimate $M_2(t)=\|\nabla^2 f_t\|_\infty^2$.
Indeed, Taylor's formula along the negative gradient direction and $f\ge0$ give $|\nabla f|^2\le2f\|\nabla^2 f\|_\infty$.
Apply $\partial_{ij}$ to the equation, multiply by $2\partial_{ij}f$, and sum over $i,j$.
The diffusion absorbs the terms containing $\nabla^3 f$ with a remainder bounded by $C|\nabla\bar a|^2M_2(t)/\lambda$.
The terms involving $|\nabla\bar{c}||\nabla f||\nabla^2 f|$ are bounded by $C(1+\|\nabla f\|_\infty^2)\|\nabla^2 f\|_\infty\le C_T(1+M_2(t))$.
The bounds on $\nabla^2\bar a$, $\bar{c}$ and $\nabla^2\bar{c}$ give the same estimate for the remaining terms, hence
\[
(\partial_t-\bar a:\nabla^2)|\nabla^2 f|^2\le C_T(1+M_2(t)).
\]
For each smooth approximant, the Gaussian decay and polynomial log-derivative bounds in~\cite[Propositions 3.6 and 3.14]{TabWS} imply that $\nabla^2 f$ tends to zero uniformly at infinity on $[0,T]$.
The maximum principle and Grönwall's inequality bound $M_2(t)$ in terms of $M_2(0)$ and the preceding uniform estimates.
Since \eqref{eq:initial-data} controls $M_2(0)$, the convolution estimate gives
\[
\sup_{0\le t\le T}\big(\|\nabla\bar{c}(t,\cdot)\|_\infty+\|\nabla^2\bar{c}(t,\cdot)\|_\infty\big)\le C_T.
\]

\smallskip

\textbf{First logarithmic derivative.}
We use Bernstein's method to estimate the logarithmic derivative.
Set
\[
g:=\nabla\log f,\qquad\varphi:=M_*-\log f.
\]
Here $M_*$ is a fixed constant chosen so that $\varphi\ge1$.
The Gaussian upper and lower bounds give $c\langle v\rangle^{2}\le \varphi\le C\langle v\rangle^{2}$.
Set 
$$
\Psi:=|g|^{2}/\varphi,\quad
\mathcal{L}_{g}:=\bar a:\nabla^{2}+2(\bar a g)\cdot\nabla,
\quad \zeta:=g\cdot\bar a g \ge 0.
$$
Using $(\partial_{t}-\mathcal{L}_{g})\varphi=\zeta-\bar{c}$ and differentiating $\Psi$, we obtain
\begin{align*}
 & \big(\partial_{t}-\mathcal{L}_{g}+2\varphi^{-1}(\bar a g)\cdot\nabla\big)\Psi\\
 & = \varphi^{-1} \big[-2\operatorname{tr}\big((\nabla g)\bar a(\nabla g)\big)+2(g\cdot\nabla\bar a):(\nabla g+g\otimes g)
 +2g\cdot\nabla \bar{c}-\Psi(\zeta-\bar{c})\big].
\end{align*}
Since $|\nabla \bar a|^{2}/\lambda\le C$, the negative quadratic term absorbs the term linear in $\nabla g$, with a remainder bounded by $C|g|^{2}$.
To estimate the cubic term, use the directional derivative bound above and $|g|/\langle v\rangle\le C\sqrt{\Psi}$.
The right-hand side is then at most
\[
C(1+\Psi)+\frac{\zeta}{\varphi}(C\sqrt{\Psi}-\Psi)\le C(1+\Psi)-\frac{\zeta\Psi}{2\varphi}\qquad(\Psi\ge C_{1}).
\]

We now apply comparison on the whole space.
For $W(v)=\langle v\rangle^m$, $m\ge2$, boundedness of $\bar a$ and the upper bound on $\varphi$ give $|\bar a:\nabla^2W|\le C_mW$ and
\[
2|(1-\varphi^{-1})\bar a g\cdot\nabla W|
\le\frac{\zeta}{2\varphi}W+\frac{2\varphi}{W}\nabla W\cdot \bar a\nabla W
\le\Big(\frac{\zeta}{2\varphi}+C_m\Big)W.
\]
Choose $C_2\ge\max(1,C_1,\sup_v\Psi(0,v))$ using \eqref{eq:initial-data}.
On $\{\Psi\ge C_2\}$, the preceding differential inequality reads
\[
\Big(\partial_t-\bar a:\nabla^2-2(1-\varphi^{-1})\bar a g\cdot\nabla+\frac{\zeta}{2\varphi}-2C\Big)\Psi\le0.
\]
For this operator, $C_2 e^{2Ct}+\varepsilon e^{L_mt}W$ is a supersolution when $L_m$ is sufficiently large.
For each smooth approximating solution, choose $m$ larger than the polynomial growth order of $\Psi$ on $[0,T]$ given by~\cite[Proposition 3.14]{TabWS}.
For fixed $\varepsilon>0$ the supersolution dominates $\Psi$ on the boundary of every sufficiently large ball, and any crossing would occur where $\Psi\ge C_2$.
Comparison on these balls, followed by $\varepsilon\downarrow0$, yields $\Psi\le C_2 e^{2Ct}$ and hence $|g|\le C_T\langle v\rangle$, independently of $m$.

\smallskip

\textbf{Second logarithmic derivative.}
Let $y_{ij}=\partial_{ij}f/f$.
Differentiating the original equation twice and dividing by $f$ gives
\[
\begin{aligned}(\partial_{t}-\mathcal{L}_{g})y_{ij} & =\sum_{k,l}\Big[(\partial_{i}\bar a_{kl})(\partial_{k}y_{lj}+g_{k}y_{lj})+(\partial_{j}\bar a_{kl})(\partial_{k}y_{li}+g_{k}y_{li})\Big]\\
 & \quad+(\partial_{ij}\bar a):y+\partial_{i}\bar{c}\,g_{j}+\partial_{j}\bar{c}\,g_{i}+\partial_{ij}\bar{c}.
\end{aligned}
\]
Here $|\nabla \bar a||g|\le C\langle v\rangle^{\gamma+2}\le C$.
Multiply each component by $2y_{ij}$ and sum.
Use $|\nabla \bar a|^{2}/\lambda\le C$ to absorb the terms involving $\nabla y$, and use the coefficient bounds already obtained for the remaining terms.
We obtain
\[
(\partial_{t}-\mathcal{L}_{g})|y|^{2}\le C(|y|^{2}+\langle v\rangle^{2}).
\]
For each fixed $m\ge2$, we have $|\mathcal{L}_{g}\langle v\rangle^{m}|\le C_{m}\langle v\rangle^{m}$ because $\bar a$ is bounded and $|\bar a g|\le C\langle v\rangle$.
Thus $Ce^{Lt}\langle v\rangle^{4}$ is a supersolution and dominates the initial data by \eqref{eq:initial-data}.
As above, add $\varepsilon e^{L_m t}\langle v\rangle^m$, taking $m$ larger than the growth order of $|y|^2$ given by~\cite[Proposition 3.14]{TabWS} and $y=\nabla^2\log f+g\otimes g$.
Comparison on large balls and then $\varepsilon\downarrow0$ give $|y|^2\le Ce^{Lt}\langle v\rangle^4$.
Since $\nabla^{2}\log f=y-g\otimes g$, we obtain $|\nabla^{2}\log f|\le C_{T}\langle v\rangle^{2}$.

\smallskip

Finally, let $\eta_{1/n}$ be a standard mollifier and $\chi_n(v)=\chi(v/n)$ a smooth cutoff equal to $1$ on $B(0,n)$ and $0$ outside $B(0,2n)$, with $0\le\chi\le1$.
Set
\[
\ell_n=\chi_n(\eta_{1/n}*\log f_0)-(1-\chi_n)|v|^2,\qquad
f_{0,n}=\frac{e^{\ell_n}}{\int e^{\ell_n}\,\mathrm{d}v}.
\]
The two Gaussian bounds on $f_0$ give $ce^{-C|v|^2}\le e^{\ell_n(v)}\le Ce^{-c|v|^2}$ uniformly in $n$.
Since $\ell_n\to\log f_0$ locally in $C^2$, dominated convergence gives $\int e^{\ell_n}\,\mathrm{d}v\to1$ and $W_2(f_{0,n},f_0)\to0$.
The product rule, $|\log f_0|\le C\langle v\rangle^2$ and $|\nabla^j\chi_n|\le Cn^{-j}$ for $j=1,2$ give the bounds in \eqref{eq:initial-data} uniformly in $n$.
Each $f_{0,n}$ agrees with a Maxwellian outside a ball and satisfies the assumptions of Tabary~\cite[Theorem 1.2]{TabWS}.
Its moments, entropy and Fisher information are uniformly controlled, so the preceding estimates hold for $f_{t,n}$ with constants independent of $n$.

The uniform $L^\infty$ bound for $f_{t,n}$ and the boundedness of $f_t$ on $[0,T]$ from~\cite[Section 11]{GS} give the convolution bound required by Fournier--Guérin~\cite[Theorem 1.3]{FouGue09}, by the same split at $|v-w|=1$.
Their stability estimate yields
\[
\sup_{0\le t\le T}W_2(f_{t,n},f_t)\le C_T W_2(f_{0,n},f_0)\longrightarrow0.
\]
For each $t>0$, the Gaussian upper bound and the log-gradient estimate give local equicontinuity of $f_{t,n}$, so the Wasserstein limit is also the locally uniform limit.
The common Gaussian lower bound gives locally uniform convergence of the logarithms.
Testing against compactly supported smooth functions passes both derivative bounds to $\log f_t$ in distributions, hence pointwise by smoothness.
At $t=0$ the bounds follow from the initial assumptions.
\end{proof}

We now use Proposition~\ref{prop:reference-estimates} to derive the flux bounds needed in Subsection \ref{sec:dissipation-absorption}.
\begin{proof}[Proof of Lemma \ref{lem:reference-flux}]
Let $r=|v-w|>0$.
Use \eqref{eq:reference-gradient-increment} to bound the difference of logarithmic gradients, then multiply by $a(v-w)$ to get \eqref{eq:flux-kernel}.
Differentiate the kernel once and use the bound containing the factor $r$ for the same gradient difference together with the second derivative bound of Proposition~\ref{prop:reference-estimates}.
We obtain
\[
\begin{aligned}|\nabla_{v}\mathcal{J}_{t}(v,w)| & \le|\nabla a(v-w)|\,|\nabla\log f_{t}(v)-\nabla\log f_{t}(w)|+|a(v-w)|\,|\nabla^{2}\log f_{t}(v)|\\
 & \le Cr^{\gamma+2}(\langle v\rangle^{2}+\langle w\rangle^{2}).
\end{aligned}
\]
This proves \eqref{eq:flux-kernel-derivative}.
For the Coulomb case, see Feng--Wang~\cite[Lemma 4.4]{FW2}.
On compact sets the kernel is bounded, and its derivative has at most an integrable $r^{-1}$ singularity.
When integrating by parts outside a ball of radius $\varepsilon$, the boundary term is $O(\varepsilon^{2})$, so these derivatives are also the distributional derivatives.

By tangentiality, $v\cdot\mathcal{J}_{t}(v,w)=w\cdot\mathcal{J}_{t}(v,w)$.
Thus to control $J_{t}$, $v\cdot J_{t}$ and their spatial derivatives, it suffices to multiply the kernel and its first derivative by $1+|w|$ and integrate against $f_{t}(w)$.
When $|v|\ge2$ and $|w|\le|v|/2$, $r$ is comparable to $\langle v\rangle$, and the preceding two bounds respectively give
\[
|\mathcal{J}_{t}(v,w)|\le C\langle v\rangle^{\gamma+3},\qquad|\nabla_{v}\mathcal{J}_{t}(v,w)|\le C\langle v\rangle^{\gamma+4}.
\]
On the complement, $\langle v\rangle\le C\langle w\rangle$, the Gaussian upper bound absorbs all polynomial weights, and $r^{\gamma+2}$ is integrable on the unit ball.
This gives the spatial estimates in \eqref{eq:macroscopic-flux} and \eqref{eq:macroscopic-flux-derivatives}.
Finally, the equation for the reference solution and Proposition~\ref{prop:reference-estimates} give
\[
2|\partial_{t}\log f_{t}|=|\nabla\cdot J_{t}+J_{t}\cdot\nabla\log f_{t}|\le C\langle v\rangle^{\gamma+4}.
\]
This completes the proof.
\end{proof}

\subsection{Bounds on Fisher information and the fourth moment}\label{sec:particle-estimates}

\begin{proof}[Proof of Lemma \ref{lem:particle-information}]
The estimate \eqref{eq:fisher-estimates} follows directly from \cite[Proposition 2.3]{Du}.
To control the mean fourth moment, it suffices to compute the increment in one collision.
Using $v_{i}=u_{ij}+\frac{1}{2}r_{ij}e_{ij}$ and $v_{j}=u_{ij}-\frac{1}{2}r_{ij}e_{ij}$, we obtain
\[
|v_{i}|^{4}+|v_{j}|^{4}=2\bigg(|u_{ij}|^{2}+\frac{r^{2}_{ij}}{4}\bigg)^{2}+2r^{2}_{ij}(u_{ij}\cdot e_{ij})^{2}.
\]
The first term is constant along the angular fiber.
In the second term, $(u_{ij}\cdot e_{ij})^{2}-|u_{ij}|^{2}/3$ is a spherical harmonic of degree two with eigenvalue $-6$, see~\cite[proof of Lemma 2.4]{Du}.
Using $1-e^{-x}\le x$ for $x\ge0$, we have
\[
\begin{aligned}\frac{1}{h}(P^{ij}_{h}-I)(|v_{i}|^{4}+|v_{j}|^{4}) & =\frac{2r^{2}_{ij}}{h}(1-e^{-6hr^{\gamma}_{ij}})\bigg(\frac{|u_{ij}|^{2}}{3}-(u_{ij}\cdot e_{ij})^{2}\bigg)\\
 & \le Cr^{\gamma+2}_{ij}(\langle v_{i}\rangle^{2}+\langle v_{j}\rangle^{2}).
\end{aligned}
\]
By \eqref{eq:fourth-moment-definition}, the other $N-2$ summands of $M_4$ do not change in this collision, so \eqref{eq:particle-generator} gives
\[
L^{N,h}M_4=\frac{2}{N(N-1)}\sum_{i<j}\frac{1}{h}(P_h^{ij}-I)(|v_i|^4+|v_j|^4).
\]
Throughout the parameter range, $r^{\gamma+2}\le1+r^{-2}$.
Summing the two velocity weights over unordered pairs gives the sum over $i\ne j$ below.
For the singular term containing $\langle v_{j}\rangle^{2}$, fix all velocities except $v_{i}$ and apply the three-dimensional Hardy inequality in $v_{i}$ with center $v_{j}$.
Since $\langle v_{j}\rangle^{2}$ is independent of $v_{i}$,
\[
\begin{aligned}\frac{1}{N(N-1)}\sum_{i\ne j}\int\frac{\langle v_{j}\rangle^{2}}{r^{2}_{ij}}F_{t}\,\mathrm{d}\bm{v} & \le\frac{4}{N(N-1)}\sum_{i}\int|\nabla_{i}\sqrt{F_{t}}|^{2}\sum_{j\ne i}\langle v_{j}\rangle^{2}\,\mathrm{d}\bm{v}\\
 & \le\frac{KI(F_{t})}{N-1}\le2KM.
\end{aligned}
\]
In the second line we use that $\nabla_{i}\sqrt{F_{t}}$ vanishes almost everywhere on $\{E_{N}>KN\}$ and that $I(F_{t})\le NM$ by \eqref{eq:fisher-estimates}.
The nonsingular part is controlled directly by $E_{N}/N\le K$.
Since $M_4$ is bounded on the invariant energy support, we may integrate the generator identity against $F_t$ to obtain
\[
\frac{\mathrm{d}}{\mathrm{d}t}\int M_{4}F_{t}\,\mathrm{d}\bm{v}\le C_{K,M},\qquad\int M_{4}F_{t}\,\mathrm{d}\bm{v}\le\int M_{4}F_{0}\,\mathrm{d}\bm{v}+C_{K,M}t.
\]
This completes the proof.
\end{proof}

\subsection{The heat semigroup and Fisher information on the sphere}\label{sec:heat-flow}

The following estimate controls the change during a collision by the change at its endpoint, as required in Lemma~\ref{lem:endpoint-absorption}.
\begin{lemma}\label{lem:heat-increments}
Let $S_s=e^{s\Delta_{\mathbb S^2}}$ be the heat semigroup on the unit sphere.
For $u\in L^1(\mathbb S^2)$ and $0\le s\le\sigma$, we have
\begin{equation}
\|S_su-u\|_{L^1(\mathbb S^2)}\le C\|S_\sigma u-u\|_{L^1(\mathbb S^2)},\label{eq:heat-increments}
\end{equation}
with a constant independent of $s$ and $\sigma$.
\end{lemma}

\begin{proof}
Write $p_s(x,y)$ for the heat kernel and $\Delta=\Delta_{\mathbb S^2}$.
The unit sphere has dimension two and nonnegative Ricci curvature, so the Li--Yau inequality~\cite[Theorem 1.3(i)]{LY} gives $\partial_sp_s(x,y)\ge-p_s(x,y)/s$.
For fixed $y$, the kernel has integral one in $x$, and its time derivative has integral zero.
It follows that
\[
\int_{\mathbb S^2}|\partial_sp_s(x,y)|\,\mathrm{d}x
=2\int_{\mathbb S^2}\max\{-\partial_sp_s(x,y),0\}\,\mathrm{d}x
\le\frac{2}{s}.
\]
Thus $s\|\Delta S_s\|_{L^1\to L^1}\le2$.
For this strongly continuous contraction semigroup, the derivative bound allows us to apply the first-order estimate of Ditzian--Ivanov~\cite[Theorem 5.1]{DitzianIvanov1993}.
Writing $D(\Delta)$ for the domain of the generator on $L^1(\mathbb S^2)$, we obtain
\[
\|S_su-u\|_1\asymp\inf_{v\in D(\Delta)}
\big(\|u-v\|_1+s\|\Delta v\|_1\big)\qquad(s>0),
\]
with constants independent of $s$.
The right-hand side is nondecreasing in $s$, which gives \eqref{eq:heat-increments}.
\end{proof}

We next estimate the derivative of the Fisher information along solutions of the spherical heat equation.
\begin{proof}[Proof of Lemma \ref{lem:angular-fisher-derivative}]
Let $u=u_{\tau}$ and write $\Delta_{e}=\Delta_{\mathbb{S}^{2}}$.
Differentiate the Fisher information defined in \eqref{eq:angular-fisher-definition}, use $\partial_{\tau}u=\Delta_{e}u$, and integrate by parts to obtain
\[
\frac{d}{d\tau}I_{\mathbb{S}^{2}}(u)=-2\int\frac{|\Delta_{e}u|^{2}}{u}\,\mathrm{d}e+\int|\nabla_{e}\log u|^{2}\Delta_{e}u\,\mathrm{d}e.
\]
Using $\Delta_{e}=\sum_{k}\mathcal{R}^{2}_{k}$ and $|\nabla_{e}u|^{2}=\sum_{k}|\mathcal{R}_{k}u|^{2}$, we obtain
\[
\frac{|\Delta_{e}u|^{2}}{u}\le3\sum_{k}\frac{|\mathcal{R}^{2}_{k}u|^{2}}{u},\qquad u|\nabla_{e}\log u|^{4}\le3\sum_{k}\frac{|\mathcal{R}_{k}u|^{4}}{u^{3}}.
\]
Each rotation field $\mathcal{R}_{k}$ is divergence-free.
Integrating $\mathcal{R}_{k}[(\mathcal{R}_{k}u)^{3}/u^{2}]$ and applying the Cauchy--Schwarz inequality give
\[
\int\frac{|\mathcal{R}_{k}u|^{4}}{u^{3}}\,\mathrm{d}e=\frac{3}{2}\int\frac{(\mathcal{R}_{k}u)^{2}\mathcal{R}^{2}_{k}u}{u^{2}}\,\mathrm{d}e\le\frac{9}{4}\int\frac{|\mathcal{R}^{2}_{k}u|^{2}}{u}\,\mathrm{d}e.
\]
This is the spherical form of the fourth-power directional estimate in \cite[Proposition 2.1]{Tab}.
Apply Young's inequality to the cross term in the derivative identity and substitute the three bounds above to get
\[
\bigg|\frac{\mathrm{d}}{\mathrm{d}\tau}I_{\mathbb{S}^{2}}(u)\bigg|\le\frac{5}{2}\int\frac{|\Delta_{e}u|^{2}}{u}\,\mathrm{d}e+\frac{1}{2}\int u|\nabla_{e}\log u|^{4}\,\mathrm{d}e\le C\sum^{3}_{k=1}\int\frac{|\mathcal{R}^{2}_{k}u|^{2}}{u}\,\mathrm{d}e.
\]
This completes the proof.
\end{proof}

\subsection{Coercivity and the flux pairing in the translation and dilation directions}\label{sec:flux}

Throughout this subsection we fix $t\in[0,T]$ and write $G=G_{t}$.
\begin{proof}[Proof of Lemma \ref{lem:coercivity}]
We follow Feng--Wang~\cite[Section~5.1]{FW2} in constructing the cutoff $\vartheta$.
Replace the empirical averages in \eqref{eq:weighted-covariance} by integrals against $f_{t}$, and denote the resulting weighted mass, velocity center and covariance by $\bar{\omega}_{f},\bar{v}_{f},Q_{f}$.
On the unit ball, $\omega(v)f_{t}(v)$ has a uniform positive lower bound, so $\bar{\omega}_{f}\ge c$.
For any unit vector $e$, reflection and rotation symmetry of the ball give
\[
e\cdot Q_{f}e\ge c\int_{|v|\le1}[e\cdot(v-\bar{v}_{f})]^{2}\,\mathrm{d}v\ge c\int_{|v|\le1}(e\cdot v)^{2}\,\mathrm{d}v\ge c'>0.
\]
The three weighted moment functions are bounded, and the formula for $Q$ in terms of these moments has a uniform modulus of continuity on $\bar{\omega}\ge c/2$.
We can therefore choose two concentric balls of fixed radii around the reference moment vector so that $\bar{\omega}\ge c/2$ and $Q\ge c'I/2$ in the larger ball.
Take a smooth cutoff $0\le \vartheta\le1$ of the three empirical moments, equal to $1$ in the smaller ball and supported in the larger one.
The moment functions have bounded first derivatives, so $|\nabla_{i}\vartheta|\le C/N$.
We only use the cutoff at a fixed time.

Under the product law $G$, each empirical moment is an average of bounded independent random variables.
Hoeffding's inequality~\cite{Hoe} gives $G(\vartheta<1)\le Ce^{-cN}$.
For any probability density $F$, take $0<\varepsilon_0<c$ and set $X=\varepsilon_0\mathbf{1}_{\{\vartheta<1\}}$ in \eqref{eq:entropy-variational} to obtain
\[
\varepsilon_0 F(\vartheta<1)\le H_{N}(F\,|\,G)+\frac{1}{N}\log\big[1+(e^{\varepsilon_0 N}-1)G(\vartheta<1)\big]\le H_{N}(F\,|\,G)+\frac{C}{N}.
\]

\smallskip

We now prove the dissipation lower bound.
The projection subtracts a component of the form $\alpha+\sigma v_{i}$, which leaves $z_{ij}\times(p_{i}-p_{j})$ unchanged.
Set $x_{i}=v_{i}-\bar{v}_{\omega}$, so that
\[
\sum_{i}\omega_{i}x_{i}=\sum_{i}\omega_{i}p^{\perp}_{i}=0,\qquad\sum_{i}\omega_{i}x_{i}\cdot p^{\perp}_{i}=0.
\]
We expand the weighted sum of squared cross products to isolate the tangential and covariance terms that give the lower bound.
Since $z_{ij}=x_{i}-x_{j}$, first use $|a\times b|^{2}=|a|^{2}|b|^{2}-(a\cdot b)^{2}$ and then rewrite the sum over $i<j$ as half the sum over all ordered pairs.
Write
\[
M=\frac{1}{N}\sum_{i}\omega_{i}\,x_{i}\otimes p^{\perp}_{i},
\]
and let $\|\cdot\|_{\mathrm{F}}$ denote the Frobenius norm.

First expand $|x_{i}-x_{j}|^{2}|p^{\perp}_{i}-p^{\perp}_{j}|^{2}$.
The cross terms containing only one of $x_{i}\cdot x_{j}$ and $p^{\perp}_{i}\cdot p^{\perp}_{j}$ vanish after summing over $i$ or $j$, since $\sum_{i}\omega_{i}x_{i}=\sum_{i}\omega_{i}p^{\perp}_{i}=0$.
The product of the two inner products gives $2N\|M\|^{2}_{\mathrm{F}}$.
Thus
\[
\begin{aligned} & \frac{1}{2N}\sum_{i,j}\omega_{i}\omega_{j}\big(|x_{i}|^{2}+|x_{j}|^{2}-2x_{i}\cdot x_{j}\big)\big(|p^{\perp}_{i}|^{2}+|p^{\perp}_{j}|^{2}-2p^{\perp}_{i}\cdot p^{\perp}_{j}\big)\\
 & \qquad=\bar{\omega}\sum_{i}\omega_{i}|x_{i}|^{2}|p^{\perp}_{i}|^{2}+(\operatorname{tr}Q)\sum_{i}\omega_{i}|p^{\perp}_{i}|^{2}+2N\|M\|^{2}_{\mathrm{F}}.
\end{aligned}
\]

Next expand the square of the inner product.
Separate the inner products with matching indices, $x_{i}\cdot p^{\perp}_{i}+x_{j}\cdot p^{\perp}_{j}$, from those with different indices, $x_{i}\cdot p^{\perp}_{j}+x_{j}\cdot p^{\perp}_{i}$.
The terms multiplying the two groups again vanish by the two weighted mean conditions.
For the part with matching indices we also use $\sum_{i}\omega_{i}x_{i}\cdot p^{\perp}_{i}=0$.
In the part with different indices, $(x_{i}\cdot p^{\perp}_{j})^{2}$ and $(x_{j}\cdot p^{\perp}_{i})^{2}$ together give the term involving $Q$, and $(x_{i}\cdot p^{\perp}_{j})(x_{j}\cdot p^{\perp}_{i})$ gives the trace term.
Hence
\[
\begin{aligned} & \frac{1}{2N}\sum_{i,j}\omega_{i}\omega_{j}\big(x_{i}\cdot p^{\perp}_{i}+x_{j}\cdot p^{\perp}_{j}-x_{i}\cdot p^{\perp}_{j}-x_{j}\cdot p^{\perp}_{i}\big)^{2}\\
 & \qquad=\bar{\omega}\sum_{i}\omega_{i}(x_{i}\cdot p^{\perp}_{i})^{2}+\sum_{i}\omega_{i}p^{\perp}_{i}\cdot Qp^{\perp}_{i}+N\operatorname{tr}(M^{2}).
\end{aligned}
\]
The two products of inner products above can be expressed directly in terms of $M$ by
\[
\begin{aligned}\frac{1}{N}\sum_{i,j}\omega_{i}\omega_{j}(x_{i}\cdot x_{j})(p^{\perp}_{i}\cdot p^{\perp}_{j}) & =N\|M\|^{2}_{\mathrm{F}},\\
\frac{1}{N}\sum_{i,j}\omega_{i}\omega_{j}(x_{i}\cdot p^{\perp}_{j})(x_{j}\cdot p^{\perp}_{i}) & =N\operatorname{tr}(M^{2}).
\end{aligned}
\]
Subtracting the two expansions gives the full identity
\[
\begin{aligned} & \frac{1}{N}\sum_{i<j}\omega_{i}\omega_{j}|z_{ij}\times(p_{i}-p_{j})|^{2}\\
 & =\bar{\omega}\sum_{i}\omega_{i}|x_{i}\times p^{\perp}_{i}|^{2}+\sum_{i}\omega_{i}p^{\perp}_{i}\cdot\big[(\operatorname{tr}Q)I-Q\big]p^{\perp}_{i}+N\big(2\|M\|^{2}_{\mathrm{F}}-\operatorname{tr}(M^{2})\big).
\end{aligned}
\]
The three terms on the right-hand side are nonnegative and are, in order, the tangential term, the covariance term and the term involving $M$.
In the last term, $2\|M\|_{\mathrm{F}}^{2}-\operatorname{tr}(M^{2})=\|M\|_{\mathrm{F}}^{2}+\frac12\|M-M^{\mathsf T}\|_{\mathrm{F}}^{2}$.
In the covariance term, the smallest eigenvalue $\kappa$ of $(\operatorname{tr}Q)I-Q$ equals the sum of the two smallest eigenvalues of $Q$.
Retaining the first two terms gives
\begin{equation}
\frac{1}{N}\sum_{i<j}\omega_{i}\omega_{j}|z_{ij}\times(p_{i}-p_{j})|^{2}\ge\bar{\omega}\sum_{i}\omega_{i}|x_{i}\times p^{\perp}_{i}|^{2}+\kappa\sum_{i}\omega_{i}|p^{\perp}_{i}|^{2}.\label{eq:cross-product-expansion}
\end{equation}

Feng--Wang~\cite[Proposition 5.8, (5.6) and (5.9)]{FW2} give the corresponding expansion and retain only the second term in their lower bound for the dissipation.
Compared with the covariance term alone, retaining the tangential term reduces the weight on the squared component of the empirical flux discrepancy perpendicular to $v_{i}$ from $\langle v_{i}\rangle^{-\gamma}$ to $\langle v_{i}\rangle^{-\gamma-2}$ in \eqref{eq:dual-weight}.

For $r_{ij}>0$, the inequality $r_{ij}\le\langle v_{i}\rangle\langle v_{j}\rangle$ and $\gamma<0$ give $r^{\gamma}_{ij}\ge \omega_{i}\omega_{j}$.
Removing the particle pairs with $r_{ij}<r_{0}$ from the left-hand side of \eqref{eq:cross-product-expansion} costs at most
\[
\frac{1}{N}\sum_{i<j:\,r_{ij}<r_{0}}\omega_{i}\omega_{j}|z_{ij}\times(p_{i}-p_{j})|^{2}\le\frac{2r^{2}_{0}}{N}\sum_{i<j}\omega_{i}\omega_{j}(|p^{\perp}_{i}|^{2}+|p^{\perp}_{j}|^{2})\le2r^{2}_{0}\sum_{i}\omega_{i}|p^{\perp}_{i}|^{2}.
\]
On $\operatorname{supp}\vartheta$, $\kappa$ has a uniform positive lower bound and $|\bar{v}_{\omega}|$ is uniformly bounded.
Choose $r_{0}$ so that $2r^{2}_{0}\le\kappa/2$ on this support.
The covariance term then absorbs the loss above.
Using
\[
|v_{i}\times p^{\perp}_{i}|^{2}\le2|x_{i}\times p^{\perp}_{i}|^{2}+2|\bar{v}_{\omega}|^{2}|p^{\perp}_{i}|^{2},
\]
and dividing \eqref{eq:cross-product-expansion} by $N$, we obtain \eqref{eq:coercivity} since $N(N-1)\le N^{2}$.
\end{proof}

For the common translation and dilation components, we adapt the estimate of Feng--Wang~\cite[Definition 5.9 and Lemma 5.12]{FW2} to the retained flux in \eqref{eq:empirical-defect}.
\begin{proof}[Proof of Lemma \ref{lem:translation-dilation-flux}]
Write $F=F_t$ and decompose $\Xi_{i}$ as in \eqref{eq:flux-projection}.
Write
\[
\overline{J_{t}}=\frac{1}{N}\sum_{i}J_{t}(v_{i}),\qquad\overline{L}=\frac{1}{N}\sum_{i}v_{i}\cdot J_{t}(v_{i}).
\]
Using \eqref{eq:flux-cancellation}, sum the projected decomposition and also sum its inner products with $v_{i}-\bar{v}_{\omega}$.
This gives
\[
\mu=\frac{\bar{v}_{\omega}\cdot\overline{J_{t}}-\overline{L}}{\operatorname{tr}Q},\qquad\lambda=-\frac{\overline{J_{t}}}{\bar{\omega}}-\mu\bar{v}_{\omega}.
\]
On a neighborhood of $\operatorname{supp}\vartheta$, $\bar{\omega}$ and $\operatorname{tr}Q$ have uniform positive lower bounds, and the derivatives of all three weighted empirical moments with respect to $v_{i}$ are $O(N^{-1})$.
On the energy support of $F$, \eqref{eq:macroscopic-flux} gives $|\overline{J_{t}}|+|\overline{L}|\le C_{K}$.
Using the spatial derivative bounds in \eqref{eq:macroscopic-flux-derivatives}, we obtain
\[
|\lambda|+|\mu|\le C(|\overline{J_{t}}|+|\overline{L}|),\qquad|\nabla_{i}\lambda|+|\nabla_{i}\mu|\le C_{K}\frac{\langle v_{i}\rangle^{\gamma+4}}{N}.
\]
The vector field $\vartheta\omega_i(\lambda+\mu v_i)$ extends by zero outside this neighborhood.
Since $F$ has finite Fisher information and bounded energy support, we can use $\nabla_i F=F(p_i+\nabla_i\log G)$ to integrate by parts in \eqref{eq:translation-dilation-flux}.
This gives
\[
\begin{aligned} & -\frac{1}{N}\sum_{i}\int \vartheta F\omega_{i}p_{i}\cdot(\lambda+\mu v_{i})\,\mathrm{d}\bm{v}\\
 & \quad=\frac{1}{N}\sum_{i}\int F\big[\nabla_{i}\cdot\big(\vartheta \omega_{i}(\lambda+\mu v_{i})\big)+\vartheta \omega_{i}(\lambda+\mu v_{i})\cdot\nabla_{i}\log G\big]\,\mathrm{d}\bm{v}.
\end{aligned}
\]
When the derivative falls on $\vartheta,\lambda,\mu$, the derivative bounds above and the energy cutoff bound the sum of the absolute values of the corresponding terms by
\[
\frac{C_{K}}{N^{2}}\sum_{i}\int F\omega_{i}(1+|v_{i}|)\langle v_{i}\rangle^{\gamma+4}\,\mathrm{d}\bm{v}\le\frac{C_{K}}{N^{2}}\int FE_{N}\,\mathrm{d}\bm{v}\le\frac{C_{K}}{N}.
\]
Here we use $2\gamma+5\le2$.

\smallskip

The remaining two terms pair $\vartheta\lambda$ and $\vartheta\mu$, respectively, with the empirical averages of
\[
\frac{\nabla(\omega f_{t})}{f_{t}},\qquad\frac{\nabla\cdot(v\omega f_{t})}{f_{t}}.
\]

These two functions are bounded and have zero integral against $f_{t}$.
By antisymmetry and tangentiality of the flux kernel, $J_{t}$ and $v\cdot J_{t}$ also have zero integral against $f_{t}$, and \eqref{eq:macroscopic-flux} shows that they grow at most linearly.
For any coordinate $X$ of these four functions, the Gaussian upper bound gives $\mathbb E_{f_t}e^{cX^2}\le C$ uniformly on $[0,T]$.
As $X$ is centered, the sub-Gaussian moment bounds in~\cite[Theorem 2.6]{Wain2019} give $\mathbb E_{f_t}e^{sX}\le e^{Cs^2}$ for every $s\in\mathbb R$.
Under the product law $G$, independence gives the same bound for the normalized sum
\[
\overline X=\frac{1}{N}\sum_i X(v_i),\qquad
\mathbb E_G e^{s\sqrt N\,\overline X}
=\big(\mathbb E_{f_t}e^{sX/\sqrt N}\big)^N\le e^{Cs^2}.
\]
The same sub-Gaussian characterization now yields $\mathbb E_G e^{c'N|\overline X|^2}\le C'$ for some $c'>0$ independent of $N$ and $t$.
Taking $c'|\overline X|^2$ in \eqref{eq:entropy-variational} gives
\[
\int F|\overline{X}|^{2}\,\mathrm{d}\bm{v}\le C\big[H_{N}(F\,|\,G)+N^{-1}\big].
\]
By $|\lambda|+|\mu|\le C(|\overline{J_{t}}|+|\overline{L}|)$ and the Cauchy--Schwarz inequality, this bounds the remaining two pairings.
Adding the preceding contribution $C_{K}/N$ gives \eqref{eq:translation-dilation-flux}.
\end{proof}

\subsection{A weighted mean-square estimate for the empirical flux discrepancy}\label{sec:concentration}

\begin{proof}[Proof of Lemma \ref{lem:flux-concentration}]
Fix a particle $i$ and its velocity $v_{i}$, and normalize the flux and its radial pairing together.
Write $r=|v_{i}-w|$ and split into bands as in \eqref{eq:pair-selection}
\[
\begin{aligned}Z(w) & =\langle v_{i}\rangle^{-\gamma-3}\big(\mathcal{J}_{t}(v_{i},w),v_{i}\cdot\mathcal{J}_{t}(v_{i},w)\big),\\
Z_{\ell}(w) & =Z(w)\mathbf{1}_{\{r<r_{0},\ 2^{\ell}\le\sqrt{1+|v_{i}|^{2}+|w|^{2}}<2^{\ell+1}\}}\quad(\ell\ge\ell_{0}),\\
Z_{*}(w) & =Z(w)-\sum_{\ell\ge\ell_{0}}Z_{\ell}(w).
\end{aligned}
\]
If $Z_{\ell}(w)\ne0$, then $v_{i},w\in B_{\ell}$.
We therefore only need $L_{i}=\{\ell\ge\ell_{0}:v_{i}\in B_{\ell}\}$, whose cardinality is uniformly bounded.
For each index $\nu\in\{*\}\cup L_{i}$, define
\[
\bar{Z}_{\nu}=\int Z_{\nu}(w)f_{t}(w)\,\mathrm{d}w,\qquad Y_{\nu}=\sum_{j\ne i}\big(Z_{\nu}(v_{j})-\bar{Z}_{\nu}\big),\qquad S_{i}=Y_{*}+\sum_{\ell\in L_{i}}\mathbf{1}_{\mathcal{C}_{\ell}^{c}}Y_{\ell}.
\]
The reference flux corresponds to the full mean of $Z$, and the empirical flux includes only the retained bands.
Thus \eqref{eq:empirical-defect} gives
\[
\langle v_{i}\rangle^{-\gamma-3}(\Xi_{i},v_{i}\cdot\Xi_{i})=\frac{S_{i}}{N-1}-\sum_{\ell\in L_{i}}\mathbf{1}_{\mathcal{C}_{\ell}}\bar{Z}_{\ell}.
\]
Since $\gamma+4-2(\gamma+3)=-\gamma-2$, squaring this identity with weight $\langle v_i\rangle^{\gamma+4}$ recovers the quantity in the lemma.
It remains to estimate the centered sum and the omitted conditional means separately.

\smallskip

We first estimate the flux on each fixed velocity band.
For $r\ge r_{0}$,
\[
|Z(w)|\le C_{r_{0}}\langle w\rangle^{2}.
\]
When $\langle v_{i}\rangle$ and $\langle w\rangle$ are within a factor of two of one another, the bound follows from \eqref{eq:flux-kernel} and $r^{\gamma+2}\le C_{r_{0}}$.
When one is more than twice the other, $r$ is comparable to the larger velocity weight, and \eqref{eq:flux-kernel} gives $|\mathcal{J}_{t}|\le C\max(\langle v_{i}\rangle,\langle w\rangle)^{\gamma+3}$.
By $v_{i}\cdot\mathcal{J}_{t}=w\cdot\mathcal{J}_{t}$, we can use the smaller velocity to bound the inner product.
This gives the stated bound.
For low velocities and $r<r_{0}$, $Z$ is also bounded.
On a high-velocity band with $r<r_{0}$, both $\langle v_{i}\rangle$ and $\langle w\rangle$ are comparable to $2^{\ell}$, so the second term in the minimum in \eqref{eq:flux-kernel} gives
\[
|Z_{\ell}(w)|\le C2^{-\gamma\ell}\le C\langle w\rangle^{3}.
\]

\smallskip

We now estimate the centered term $S_{i}$.
For each $\nu\in\{*\}\cup L_{i}$, the pointwise bounds give
\[
|Z_{\nu}(w)|\le C\langle w\rangle^{3},\qquad\frac{|Z_{\nu}(w)|}{\langle v_{i}\rangle^{-\gamma-2}}\le C\langle w\rangle^{2}.
\]
Thus $|\bar{Z}_{\nu}|\le C$, and the Gaussian upper bound gives, for a sufficiently small $c>0$,
\[
\int|Z_{\nu}(w)|^{2}\exp\bigg(\frac{c|Z_{\nu}(w)|}{\langle v_{i}\rangle^{-\gamma-2}}\bigg)f_{t}(w)\,\mathrm{d}w\le C.
\]
Take any coordinate $X$ of $Z_{\nu}-\bar{Z}_{\nu}$.
Using $\int Xf_{t}=0$ and $e^{x}-1-x\le x^{2}e^{|x|}/2$ gives
\[
\log\int e^{\lambda X}f_{t}\,\mathrm{d}w\le\frac{\lambda^{2}}{2}\int X^{2}e^{|\lambda X|}f_{t}\,\mathrm{d}w\le C\lambda^{2},\qquad|\lambda|\le\frac{c}{\langle v_{i}\rangle^{-\gamma-2}}.
\]
Under the product law $G_t$, conditioning on $v_i$ leaves the other velocities independent with density $f_t$.
Their logarithmic moment generating functions add, so each coordinate of $Y_{\nu}$ has a bound $CN\lambda^2$ over the same range of $\lambda$.
Bernstein's inequality~\cite[Proposition 2.9, (2.18)]{Wain2019} and a union bound over the four coordinates give
\[
\mathbb{P}_{G_{t}}(|Y_{\nu}|>u\,|\,v_{i})\le C\exp\bigg[-c\min\bigg(\frac{u^{2}}{N},\frac{u}{\langle v_{i}\rangle^{-\gamma-2}}\bigg)\bigg].
\]
Although the selection events depend on all velocities, we still have $|S_{i}|\le|Y_{*}|+\sum_{\ell\in L_{i}}|Y_{\ell}|$.
Since $|L_{i}|$ is uniformly bounded, a union bound gives the same tail bound for $S_{i}$, with adjusted constants.

\smallskip

The energy support $E=\{E_{N}\le KN\}$ also gives a deterministic bound.
Since $|Z_{*}(w)|\le C\langle w\rangle^{2}$, the sum of absolute values in this group is at most $CE_{N}$.
Each retained high-velocity group satisfies
\[
\mathbf{1}_{\mathcal{C}_{\ell}^{c}}\sum_{j\ne i}|Z_{\ell}(v_{j})|\le C2^{-\gamma\ell}k_{\ell}\mathbf{1}_{\mathcal{C}_{\ell}^{c}}\le\frac{CN}{2^{(\gamma+4)\ell}}.
\]
Adding the group means gives $\mathbf{1}_{E}|S_{i}|\le C_{K}N$.
Since $\langle v_{i}\rangle^{-\gamma-2}\ge1$, for $0<u\le C_{K}N$ both terms in the minimum in the tail bound above are at least $c_{K}u^{2}/(N\langle v_{i}\rangle^{-\gamma-2})$.
For $u>C_{K}N$, the tail probability of $\mathbf{1}_{E}|S_{i}|$ is zero.
Integrating the tail bound gives
\begin{equation}
\mathbb{E}_{G_{t}}\bigg[\exp\bigg(\frac{c|S_{i}|^{2}}{N\langle v_{i}\rangle^{-\gamma-2}}\mathbf{1}_{E}\bigg)\,\bigg|\,v_{i}\bigg]\le C.\label{eq:conditional-exponential-moment}
\end{equation}

On $E$, apply Jensen's inequality with weights $\langle v_{i}\rangle^{2}/(KN)$ and assign the remaining weight to zero.
Taking $c_{K}=c/K$ gives the bound on the whole space
\[
\exp\bigg(c_{K}\mathbf{1}_{E}\sum_{i}\langle v_{i}\rangle^{\gamma+4}\frac{|S_{i}|^{2}}{N^{2}}\bigg)\le1+\frac{1}{KN}\sum_{i}\langle v_{i}\rangle^{2}\bigg[\exp\bigg(\frac{c\mathbf{1}_{E}|S_{i}|^{2}}{N\langle v_{i}\rangle^{-\gamma-2}}\bigg)-1\bigg].
\]
In each term on the right-hand side, first condition on $v_{i}$ and use \eqref{eq:conditional-exponential-moment}, then use conservation of mass and energy to obtain
\[
\int\langle v\rangle^{2}f_{t}(v)\,\mathrm{d}v
=1+\int|v|^{2}f_{0}(v)\,\mathrm{d}v=2.
\]
The expectation of the left-hand side under $G_{t}$ is thus uniformly bounded.
By the variational inequality for entropy \eqref{eq:entropy-variational}, $F(E)=1$, and $N/(N-1)\le2$, we obtain
\[
\frac{1}{N}\sum_{i}\int F\langle v_{i}\rangle^{\gamma+4}\bigg|\frac{S_{i}}{N-1}\bigg|^{2}\,\mathrm{d}\bm{v}\le C_{K}\big[H_{N}(F\,|\,G_{t})+N^{-1}\big].
\]

\smallskip

Finally, we estimate the omitted conditional means.
Recall that $\pi_{\ell}(t)=\int_{B_{\ell}}f_{t}(v)\,\mathrm{d}v$.
The flux bound on the band and the Gaussian upper bound give
\[
|\bar{Z}_{\ell}|\le C2^{-\gamma\ell}\pi_{\ell}(t)\mathbf{1}_{\{v_{i}\in B_{\ell}\}},\qquad \pi_{\ell}(t)\le C\exp(-c\,2^{2\ell}).
\]
Thus $\langle v_{i}\rangle^{\gamma+4}|\bar{Z}_{\ell}|^{2}\le C2^{\ell}\mathbf{1}_{\{v_{i}\in B_{\ell}\}}$.
Using the finite overlap of the velocity bands and summing over $i$ gives
\[
\frac{1}{N}\sum_{i}\langle v_{i}\rangle^{\gamma+4}\bigg|\sum_{\ell\in L_{i}}\mathbf{1}_{\mathcal{C}_{\ell}}\bar{Z}_{\ell}\bigg|^{2}\le\frac{C}{N}\sum_{\ell\ge\ell_{0}}2^{\ell}k_{\ell}\mathbf{1}_{\mathcal{C}_{\ell}}.
\]
Lemma \ref{lem:occupancy} controls the expectation of the right-hand side under $F$.
Substituting this bound and the mean-square bound for $S_{i}$ into the decomposition at the beginning of the proof gives the conclusion.
\end{proof}

\bibliographystyle{amsalpha}
\bibliography{ref}

\end{document}